\documentclass[11pt,twoside]{article}

\usepackage[margin=1.1in]{geometry}
\usepackage{amsmath,amssymb,amsthm,mathtools}
\usepackage{booktabs}
\usepackage{microtype}
\usepackage{enumitem}
\usepackage{xcolor}
\usepackage{tikz}
\usetikzlibrary{decorations.pathreplacing,calligraphy}
\usepackage{fancyhdr}
\usepackage{footmisc}
\usepackage[colorlinks=true,linkcolor=blue!50!black,citecolor=blue!50!black,urlcolor=blue]{hyperref}

\newtheorem{theorem}{Theorem}[section]
\newtheorem{lemma}[theorem]{Lemma}
\newtheorem{proposition}[theorem]{Proposition}

\theoremstyle{remark}
\newtheorem{remark}[theorem]{Remark}
\theoremstyle{definition}

\DeclareMathOperator{\gap}{gap}
\DeclareMathOperator{\Ent}{Ent}
\DeclareMathOperator{\Var}{Var}
\DeclareMathOperator{\Cov}{Cov}
\DeclareMathOperator{\rk}{rk}
\newcommand{\KL}{D_{\mathrm{KL}}}
\newcommand{\E}{\mathbb E}
\newcommand{\Dn}{\mathcal D_n}
\newcommand{\mix}{t_{\mathrm{mix}}}
\newcommand{\TV}{\mathrm{TV}}
\newcommand{\cC}{\mathcal C}
\newcommand{\cD}{\mathcal D}
\newcommand{\cH}{\mathcal H}
\newcommand{\cE}{\mathcal E}
\newcommand{\cN}{\mathcal N}
\newcommand{\cF}{\mathcal F}
\newcommand{\cR}{\mathcal R}
\newcommand{\Energy}{\mathcal E}

\title{Mixing Time of a Random Transpositions Chain on Dyck Paths}
\author{%
  Gabriel Najmias\thanks{University of Cambridge.}
  \and
  Prasad Tetali\thanks{Carnegie Mellon University.}%
}
\date{August 2026}

\fancypagestyle{plain}{%
  \fancyhf{}%
  \fancyfoot[C]{\small\thepage}%
}

\begin{document}
\maketitle
\thispagestyle{plain}

\begin{abstract}
We prove that the lazy version of the random-transposition chain on Dyck paths of length
$2n$ mixes in $\Theta(n\log n)$ steps in total variation. At each step
the chain chooses an unordered pair of positions uniformly and swaps
the two steps, rejecting the swap if the path would go below the
horizontal axis, hence the term ``lazy." This answers a question of Cohen, Tetali and
Yeliussizov, who proved an $O(n^2\log n)$ upper bound for this chain. 

The upper bound comes from revealing the path from both ends. Legal
swaps control the entropy left after revealing either end, while a
count of the possible middle segments bounds the dependence between
them. The resulting entropy estimate reduces the problem to mixing 
from a warm start; the spectral-gap bound then completes the mixing argument.
Tracking the midpoint height shows that at least
$(\tfrac12-o(1))n\log n$ steps are needed to mix to distance $1/4$.

The bounds on the spectral gap of the unnormalized exchange
Laplacian $L_n$ are as follows:
\[
\frac{n+6}{3}\le\gap(L_n)\le n\qquad(n\ge3).
\]
An explicit eigenfunction gives the upper bound, and we conjecture
that $\gap(L_n)=n$ for every $n\ge2$.
\end{abstract}

\noindent\textbf{Formal verification.}
All mathematical results proved in this paper have been formalized
in Lean~4 with \texttt{mathlib}, starting from the chain's explicit
rational transition matrix. The formal proofs are
\texttt{sorry}-free and use only Lean's standard axioms.
The mixing upper bound takes the entropy contraction theorem
of \cite{CGM} as an explicit hypothesis; the mixing lower bound
and spectral-gap bounds require no external mathematical
hypotheses. The numerical experiments are not formalized.
A label-by-label index maps each result to its Lean theorem.
The development is available at
\url{https://github.com/Gabo-Naj/dyck-paths-mixing}.

\medskip
\noindent Use of AI. We used ChatGPT (OpenAI, GPT-5.6 Sol) to explore
proof strategies. It suggested ideas that we used in the proofs and
drafted early versions of several technical lemmas. Codex was used to help with the preparation of the \LaTeX{} manuscript, and the paper was heavily manually edited for clarity and exposition. Claude Code was used for the formalization in Lean 4. We checked and
revised the arguments to the best of our ability and take responsibility for the final paper. For clarity of exposition, the proofs are rather detailed.
\section{The chain, the result, and the strategy}\label{sec:intro}

\subsection{Setup}

A word $w\in\{U,D\}^{2n}$ with $n$ letters $U$ and $n$ letters $D$ is a \emph{Dyck word} if every prefix contains at least as many $U$'s as $D$'s:
\[
\#\{i\le k:\ w_i=U\}\;\ge\;\#\{i\le k:\ w_i=D\}\qquad(1\le k\le 2n).
\]
Let $\Dn$ denote the set of Dyck words, and $M:=|\Dn|=C_n$ the $n$-th Catalan number. Two distinct Dyck words are \emph{adjacent} if one is obtained from the other by interchanging a $U$ and a $D$ (at an arbitrary pair of positions) so that the result is again a Dyck word. Let $L_n$ be the unnormalized graph Laplacian of this adjacency structure,
\[
(L_nf)(x)=\sum_{y\sim x}\bigl(f(x)-f(y)\bigr),
\]
and let $\pi$ be the uniform probability measure on $\Dn$.

The chain $P_n$ proposes one of
$
N_n:=\binom{2n}{2}=n(2n-1)
$
unordered coordinate pairs uniformly at random and swaps the two letters, rejecting the move (i.e., holding) if the pair carries equal letters or if the swapped word is not Dyck. Consequently
\begin{equation}\label{eq:PL}
I-P_n=\frac{L_n}{N_n}.
\end{equation}
The chain is symmetric, hence reversible with respect to $\pi$. Write $\mix^{(n)}(\varepsilon)$ for its total-variation mixing time from a worst-case start.

\begin{theorem}[Main theorem]\label{thm:main}
There is an absolute constant $C<\infty$ such that for every $n\ge2$,
\[
\boxed{\ \mix^{(n)}(1/4)\ \le\ C\,n\log(en),\ }
\]
while for every fixed $\varepsilon>0$,
\[
\mix^{(n)}(1/4)\ \ge\ \Bigl(\tfrac12-\varepsilon\Bigr)\,n\log n
\qquad\text{for all sufficiently large }n .
\]
Consequently $\mix^{(n)}(\varepsilon')=\Theta_{\varepsilon'}(n\log n)$ for every fixed $\varepsilon'\in(0,1)$.
\end{theorem}

\begin{theorem}[Spectral gap]\label{thm:gapintro}
For every $n\ge3$,
\[
\frac{n+6}{3}\ \le\ \gap(L_n)\ \le\ n,
\]
and $\gap(L_2)=2$. In particular $\gap(L_n)\ge n/3$ for every $n\ge2$. Hence, the relaxation time of $P_n$ is of order $n$, up to absolute constants.
\end{theorem}

The upper bound agrees with the computed gaps, and we conjecture it is an equality; see \S\ref{sec:concl}, item~\ref{rem:exactgap}. The lower bound follows by summing conditional variances over all spatial cuts and then using the clone symmetries to retain an additional positive contribution (Appendix~\ref{app:gap}).

\paragraph{Related work.}
The chain $P_n$ was studied by Cohen, Tetali and Yeliussizov \cite{CTY}, who proved an $O(n^2\log n)$ upper bound on its $L^2$ (hence total-variation) mixing time by way of a negative-correlation property of lattice path matroids, and raised the question of the optimality of that bound. Theorem~\ref{thm:main} answers this question: the sharp order is $n\log n$. The related matroid down--up walk on the same space already has an $O(n\log n)$ mixing bound~\cite{CGM}, but it chooses a uniform legal completion after deleting a basis element, rather than proposing a uniform pair of positions. A direct comparison with that walk loses a factor of order $n$ on exchange edges whose completion degree is small; the point of the present upper-bound argument is to avoid that loss globally. The lower bound is an application of Wilson's method \cite{Wilson} to the midpoint height of the path, and the spectral-gap theorem improves the previously known $O(n^2)$ bound on the relaxation time to the optimal order $n$. For the log-concavity and high-dimensional expansion framework behind
matroid basis walks, including the related theory of Lorentzian
polynomials, see \cite{ALOV,BH20}.

\subsection{Why $n\log n$ should be possible, and the outline of the proof}

The total entropy of a point mass relative to $\pi$ is $\log C_n$, which is of order $n$.  A modified log-Sobolev inequality (MLSI) with constant of order $n$ for the unnormalized Dirichlet form --- equivalently, of order $1/n$ for the normalized chain --- would make the entropy decay by a constant factor every $O(n)$ steps, and hence reach $O(1)$ in time $O(n\log n)$. The proof establishes exactly such an inequality, except with an additive defect of size $n\log(en)$, which is harmless: it stalls the entropy decay only once the entropy has already dropped to $O(\log n)$, and from such a \emph{polynomially warm start} a linear spectral gap finishes the job in another $O(n\log n)$ steps.

The proof of the defective MLSI has four steps.

\begin{enumerate}[label=\textbf{Step \arabic*.},leftmargin=3.2em]
\item \emph{Completion cliques.} The legal exchange edges of $\Dn$ partition into cliques indexed by the facets (corank-one independent sets) of the Catalan matroid. Inside a clique with $d$ vertices, the entropy-type dissipation is at least $d^2$ times the conditional entropy on that clique (Lemma~\ref{lem:clique}).
\item \emph{One-sided factorization.} Reveal the path from the left up to its $s$-th up-step. The entropy still hidden after this reveal is paid for by completion cliques, via the entropy contraction theorem for matroids. Summing over all $s$, each clique of size $d$ is charged at most $d$ times, at cost at most $d$ per charge --- which fits exactly inside its $d^2$ dissipation budget (Proposition~\ref{prop:oneside}). By symmetry the same holds revealing from the right.
\item \emph{Two ends are nearly independent.} Reveal a fixed positive fraction of the up-steps from the left \emph{and} of the down-steps from the right. The joint law of the two revealed ends deviates from the product of its marginals only through the two boundary heights, by at most $\exp\{O(\log n)+hk/\Theta(n)\}$; and under $\pi$ the exponential moments
$\E_\pi e^{h^2/n}$ and $\E_\pi e^{k^2/n}$ grow at most polynomially
in $n$ (Sections~\ref{sec:bridge}--\ref{sec:height}).
\item \emph{Assembly.} Steps 2--3 give
$\langle f,L_n\log f\rangle_\pi\ \ge\ cn\Ent_\pi(f)-Cn\log(en)$,
the defective MLSI. Entropy then decays at rate $c/n$ until it is $O(\log n)$; a truncation argument converts this into a warm start with polynomial $\chi^2$-distance, and the linear spectral gap, $\gap(L_n)\ge n/3$ (Appendix~\ref{app:gap}), completes the mixing bound. Naturally, any linear lower bound on the gap of $L_n$ is sufficient to complete the mixing bound, so in Appendix~\ref{app:gap}, we first 
provide a simpler proof with a lower bound of $n/12$. 
\end{enumerate}

The lower bound (Section~\ref{sec:lower}) is short and independent of the rest of the paper. Sections~\ref{sec:cliques}--\ref{sec:mixing} prove the upper bound, Appendix~\ref{app:gap} proves Theorem~\ref{thm:gapintro}, and Section~\ref{sec:concl} mentions some natural open questions.

\subsection{Notation}

For a probability measure $\mu$ and $g\ge0$,
\[
\Ent_\mu(g):=\E_\mu[g\log g]-\E_\mu g\,\log\E_\mu g .
\]
For a strictly positive probability density $f$ relative to $\pi$ (that is, $\E_\pi f=1$) set
\begin{equation}\label{eq:HD}
\cH(f):=\Ent_\pi(f),\qquad
\cD_n(f):=\langle f,\,L_n\log f\rangle_\pi .
\end{equation}
Both functionals are homogeneous of degree one under $f\mapsto cf$, so the normalization $\E_\pi f=1$ is standard. With
\[
\Psi(a,b):=(a-b)(\log a-\log b)\ \ge 0,
\]
summing over edges gives the standard identity
\begin{equation}\label{eq:edgeform}
\cD_n(f)=\frac1M\sum_{\{x,y\}\ \mathrm{edge}}\Psi\bigl(f(x),f(y)\bigr).
\end{equation}
Throughout, $C,c,c',\dots$ denote absolute constants whose values may change from line to line.

\section{The lower bound}\label{sec:lower}

The lower bound is an instance of Wilson's method \cite{Wilson}: exhibit an observable with a slow, near-deterministic exponential drift, show by a martingale argument that it remains large for $(\tfrac12-\varepsilon)n\log n$ steps, and check that it is small at stationarity. The natural observable here is the height of the path at its midpoint.

For $x\in\Dn$ define the \emph{midpoint height}
\[
H(x):=\#\{i\le n:\ x_i=U\}-\#\{i\le n:\ x_i=D\}\ \in\ [0,n].
\]
Let $(X_t)_{t\ge0}$ be the discrete-time chain started at the extremal word $X_0=U^nD^n$, and write $H_t:=H(X_t)$, so that $H_0=n$.

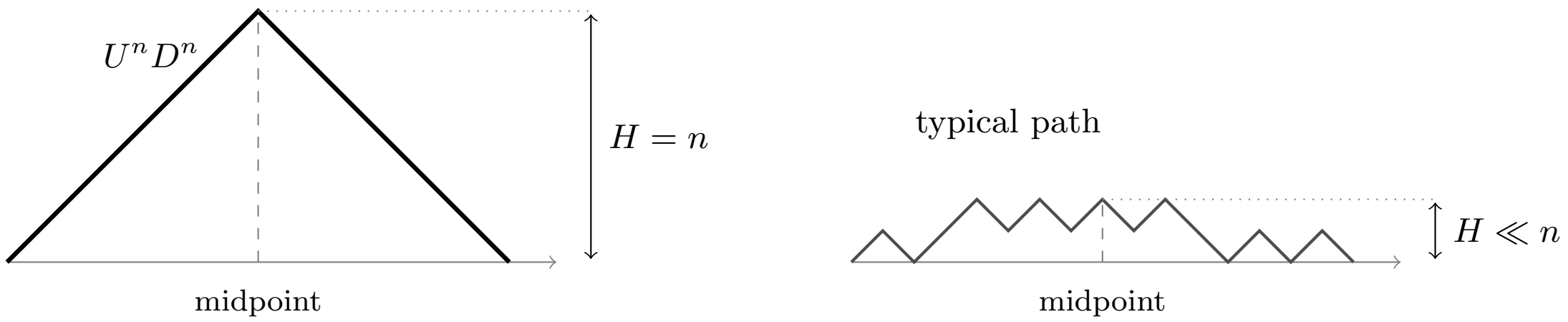
\begin{figure}[t]
\centering
\begin{tikzpicture}[x=2.9mm,y=2.9mm]
\draw[->,gray] (0,0) -- (17.5,0);
\draw[very thick] (0,0) -- (8,8) -- (16,0);
\draw[dashed,gray] (8,0) -- (8,8);
\draw[dotted,gray] (8,8) -- (18.6,8);
\draw[<->] (18.6,0.1) -- (18.6,7.9);
\node[right] at (18.7,4) {\footnotesize $H=n$};
\node[below] at (8,-0.4) {\scriptsize midpoint};
\node at (4.6,6.6) {\footnotesize $U^nD^n$};
\begin{scope}[xshift=78mm]
\draw[->,gray] (0,0) -- (17.5,0);
\draw[thick,gray!60!black] (0,0)--(1,1)--(2,0)--(3,1)--(4,2)--(5,1)--(6,2)--(7,1)
  --(8,2)--(9,1)--(10,2)--(11,1)--(12,0)--(13,1)--(14,0)--(15,1)--(16,0);
\draw[dashed,gray] (8,0) -- (8,2);
\draw[dotted,gray] (8,2) -- (18.6,2);
\draw[<->] (18.6,0.1) -- (18.6,1.9);
\node[right] at (18.7,1) {\footnotesize $H\ll n$};
\node[below] at (8,-0.4) {\scriptsize midpoint};
\node at (5,4.4) {\footnotesize typical path};
\end{scope}
\end{tikzpicture}
\caption{The observable driving the lower bound. From the extremal start
$U^nD^n$, the midpoint height is $H=n$, whereas under stationarity
$H=O(\sqrt{n\log n})$ with high probability
(Lemma~\ref{lem:statheight}). Given the current path, the expected
height after the next step is at least $\rho H$, where
$\rho=1-\tfrac2{2n-1}$ (Lemma~\ref{lem:drift}). Together with the
concentration estimate, this gives the
$(\tfrac12-o(1))\,n\log n$ mixing-time lower bound.}
\label{fig:lower}
\end{figure}

\begin{lemma}[Drift]\label{lem:drift}
Let $n\ge2$ and set $\rho:=1-\dfrac2{2n-1}$. Then $\E[H_{t+1}\mid X_t]\ \ge\ \rho\,H_t$.
\end{lemma}

\begin{proof}
Let $h=H_t$. The first $n$ coordinates of $X_t$ carry $\frac{n+h}2$ up-steps and $\frac{n-h}2$ down-steps; the last $n$ carry $\frac{n-h}2$ up-steps and $\frac{n+h}2$ down-steps. Note that only proposals pairing one coordinate from each half can change $H$, and any accepted such swap changes it by exactly $\pm2$.

A proposal pairing a first-half $D$ with a second-half $U$ moves an up-step earlier; it raises the path between the two coordinates, is therefore always accepted, and increases $H$ by $2$. There are exactly $\bigl(\frac{n-h}2\bigr)^2$ such pairs. A proposal pairing a first-half $U$ with a second-half $D$ decreases $H$ by $2$ \emph{if} accepted; there are at most $\bigl(\frac{n+h}2\bigr)^2$ such pairs, and we bound their acceptance probabilities by one. Hence
\[
\E[H_{t+1}-H_t\mid X_t]
\ \ge\
\frac2{N_n}\left[\Bigl(\frac{n-h}2\Bigr)^2-\Bigl(\frac{n+h}2\Bigr)^2\right]
=-\frac{2n}{N_n}\,h
=-\frac2{2n-1}\,h ,
\]
which is the claim. (The computation did not use the sign of $h$.)
\end{proof}

\begin{lemma}[Concentration]\label{lem:azuma}
For $n\ge2$ and every $t\ge1$,
\[
\Pr\Bigl[H_t\le\frac n2\,\rho^{t}\Bigr]\ \le\ \exp\Bigl(-\frac{n\,\rho^{2t}}{128}\Bigr).
\]
\end{lemma}

\begin{proof}
By Lemma~\ref{lem:drift}, $Z_t:=\rho^{-t}H_t$ is a submartingale, and its increments obey
\[
\begin{aligned}
|Z_s-Z_{s-1}|&=\rho^{-s}\bigl|H_s-\rho H_{s-1}\bigr|\\
&\le\rho^{-s}\Bigl(|H_s-H_{s-1}|+(1-\rho)H_{s-1}\Bigr)
\le\rho^{-s}\Bigl(2+\frac{2n}{2n-1}\Bigr)\le4\rho^{-s}=:c_s ,
\end{aligned}
\]
using $|H_s-H_{s-1}|\le2$ and $0\le H\le n$. The one-sided Azuma--Hoeffding inequality for submartingales with bounded increments gives
\[
\Pr\bigl[Z_t\le Z_0-\tfrac n2\bigr]\le\exp\left(-\frac{(n/2)^2}{2\sum_{s=1}^t c_s^2}\right).
\]
Since $1-\rho^2\ge1-\rho=\frac2{2n-1}$,
\[
\sum_{s=1}^t c_s^2=16\sum_{s=1}^t\rho^{-2s}\le\frac{16\,\rho^{-2t}}{1-\rho^{2}}\le8(2n-1)\,\rho^{-2t}\le16\,n\,\rho^{-2t},
\]
so the exponent is at most $-n\rho^{2t}/128$. Finally $Z_0=n$ and $H_t=\rho^tZ_t$.
\end{proof}

\begin{lemma}[Stationary midpoint height]\label{lem:statheight}
For every $L\ge0$,\quad
$\pi\bigl(H\ge L\bigr)\ \le\ (n+1)\,e^{-L^2/2n}$.
\end{lemma}

\begin{proof}
Write $H=2S-n$, where $S$ is the number of up-steps among the first $n$ coordinates. Under the uniform measure on \emph{balanced} words, $S$ is hypergeometric with mean $n/2$, and Hoeffding's inequality for sampling without replacement \cite{Hoe} gives
$\Pr_{\mathrm{bal}}[S\ge\tfrac n2+\tfrac L2]\le e^{-2(L/2)^2/n}=e^{-L^2/2n}$.
Note that a uniform balanced word (of the $\binom{2n}{n}$) is Dyck with probability exactly $1/(n+1)$.
\end{proof}

\begin{proposition}[Lower bound]\label{prop:lower}
Fix $\varepsilon\in(0,\tfrac12)$ and let $t=t(n)=\bigl\lfloor(\tfrac12-\varepsilon)\,n\log n\bigr\rfloor$. Then, with $X_0=U^nD^n$,
\[
\bigl\|\Pr[X_t\in\cdot\,]-\pi\bigr\|_{\TV}\ \longrightarrow\ 1
\qquad(n\to\infty).
\]
Consequently $\mix^{(n)}(\varepsilon')\ge(\tfrac12-o(1))\,n\log n$ for every fixed $\varepsilon'\in(0,1)$.
\end{proposition}

\begin{proof}
Since $\log(1/\rho)=\log\bigl(1+\frac2{2n-3}\bigr)\le\frac2{2n-3}$,
\[
t\log(1/\rho)\ \le\ \Bigl(\frac12-\varepsilon\Bigr)n\log n\cdot\frac2{2n-3}
\ \le\ \Bigl(\frac12-\frac\varepsilon2\Bigr)\log n
\]
for all large $n$, so $\rho^{t}\ge n^{-1/2+\varepsilon/2}$ and hence
\[
\frac n2\,\rho^t\ \ge\ \tfrac12\,n^{1/2+\varepsilon/2}\ \ge\ n^{1/2+\varepsilon/4}=:L_n,
\qquad
n\,\rho^{2t}\ \ge\ n^{\varepsilon}.
\]
By Lemma~\ref{lem:azuma}, $\Pr[H_t\le L_n]\le e^{-n^\varepsilon/128}\to0$, while by Lemma~\ref{lem:statheight}, $\pi(H\ge L_n)\le(n+1)e^{-n^{\varepsilon/2}/2}\to0$. With $A_n:=\{x:H(x)\ge L_n\}$,
\[
\bigl\|\Pr[X_t\in\cdot\,]-\pi\bigr\|_{\TV}\ \ge\ \Pr[X_t\in A_n]-\pi(A_n)\ \to\ 1 .
\]
For any fixed $\varepsilon'\in(0,1)$ this exceeds $\varepsilon'$ for all large $n$, so $\mix^{(n)}(\varepsilon')>t$; since $\varepsilon\in(0,\tfrac12)$ was arbitrary, the claim follows.
\end{proof}

\section{Completion cliques and their dissipation budget}\label{sec:cliques}

\subsection{Dyck words as bases of the Catalan matroid}

Recall that $\Dn$ is the set of bases of the \emph{Catalan matroid}, a lattice-path (Schubert) matroid of rank $n$ on the ground set $[2n]$: Identify a Dyck word with the set of positions of its up-steps,
\[
B=\{b_1<\cdots<b_n\}\subseteq[2n].
\]
The Dyck word property is equivalent to
\begin{equation}\label{eq:catalan}
b_j\le 2j-1\qquad(1\le j\le n),
\end{equation}
which makes it a special case of a transversal matroid, with each such $B$ being a transversal for the family $\{1\le i\le 2j-1\}$, for $j\in[1,n]$.

For an independent set $I$ of size $n-1$ (a \emph{facet}), define its \emph{completion clique} and \emph{completion degree}
\begin{equation}\label{eq:clique}
\cC_I:=\{B\in\Dn:\ I\subset B\},\qquad d(I):=|\cC_I|.
\end{equation}
Any two distinct bases $B,B'\in\cC_I$ satisfy $B\triangle B'=\{x,y\}$ with $x\in B$, $y\in B'$: transposing the letters at positions $x$ and $y$ converts one word into the other, and both are Dyck, so $B\sim B'$. Thus $\cC_I$ spans a clique of legal edges. Conversely, every legal edge $\{B,B'\}$ lies in exactly one completion clique, namely the one of the facet $I=B\cap B'$. Hence the legal edge set is the \emph{edge-disjoint union of the completion cliques}, and the Dirichlet form \eqref{eq:edgeform} becomes
\begin{equation}\label{eq:cliqueform}
\cD_n(f)=\frac1M\sum_{I}\ \sum_{\{B,B'\}\subset\cC_I}\Psi\bigl(f(B),f(B')\bigr),
\end{equation}
the sum running over facets $I$ with $d(I)\ge2$ (while cliques of size $\le1$ contribute nothing).

\subsection{Two entropy inequalities}

\begin{lemma}[Dissipation inside a clique]\label{lem:clique}
Let $\cC$ be a finite set with $|\cC|=d$ and let $f>0$ on $\cC$. Then
\begin{equation}\label{eq:cliquediss}
\sum_{\{x,y\}\subset\cC}\Psi\bigl(f(x),f(y)\bigr)\ \ge\ d^2\,\Ent_{\mathrm{Unif}(\cC)}(f).
\end{equation}
Consequently, by \eqref{eq:cliqueform},
\begin{equation}\label{eq:budget}
\cD_n(f)\ \ge\ \frac1M\sum_I d(I)^2\,\Ent_{\cC_I}(f),
\end{equation}
where $\Ent_{\cC_I}$ denotes entropy with respect to the uniform measure on $\cC_I$.
\end{lemma}

\begin{proof}
Let $x,y$ be independent uniform points of $\cC$. Since $\Psi(a,a)=0$,
\[
\sum_{\{x,y\}\subset\cC}\Psi\bigl(f(x),f(y)\bigr)
=\frac{d^2}2\,\E\,\Psi\bigl(f(x),f(y)\bigr)
=d^2\,\Cov\bigl(f,\log f\bigr),
\]
where the covariance is under the uniform measure $\mathrm{Unif}(\cC)$ on $\cC$. Finally, by Jensen's inequality,
\[
\Cov(f,\log f)-\Ent(f)
=\E f\cdot\bigl(\log\E f-\E\log f\bigr)\ \ge\ 0 .
\]
This proves \eqref{eq:cliquediss}, and \eqref{eq:budget} follows by summing over cliques.
\end{proof}

The following is likely folklore, but for completeness, we provide a proof.

\begin{lemma}[Entropy of a subset]\label{lem:subset}
Let $S\subseteq\cC$ with $|S|=s$, $|\cC|=d$, and let $g\ge0$ on $\cC$. Then
\begin{equation}\label{eq:subset}
s\,\Ent_{\mathrm{Unif}(S)}(g)\ \le\ d\,\Ent_{\mathrm{Unif}(\cC)}(g).
\end{equation}
\end{lemma}

\begin{proof}
For a finite set $A$, let $F(A):=\sum_{x\in A}g(x)\log g(x)-G_A\log(G_A/|A|)$ with $G_A:=\sum_{A}g$, so that $F(A)=|A|\,\Ent_{\mathrm{Unif}(A)}(g)$. We set $F(\varnothing)=0$ and interpret empty-set entropy
contributions as zero. With $\phi(u):=u\log u-u+1\ge0$, one checks for every $c>0$,
\[
F_c(A):=\sum_{x\in A}\Bigl[g(x)\log\frac{g(x)}c-g(x)+c\Bigr]=\sum_{x\in A}c\,\phi\bigl(g(x)/c\bigr)\ \ge\ 0.
\]
If $G_A>0$, then $c\mapsto F_c(A)$ is minimized at the mean $c=G_A/|A|$, where it equals $F(A)$; if $G_A=0$, then $g\equiv0$ on $A$, so $F(A)=0$ (with $0\log0=0$) while $F_c(A)=|A|\,c\downarrow0$ as $c\downarrow0$. Hence, in all cases,
\[
F(A)=\inf_{c>0}\ \sum_{x\in A}c\,\phi\bigl(g(x)/c\bigr).
\]
Since every summand is nonnegative, $F$ is monotone under adding elements: $F(S)\le F(\cC)$ for $S\subseteq\cC$. This is precisely \eqref{eq:subset}.
\end{proof}

\begin{remark}
Lemma~\ref{lem:clique} says each clique of size $d$ owns a dissipation budget of $d^2$ conditional entropies; Lemma~\ref{lem:subset} says that using a sub-clique instead of the full clique can only be cheaper, at the natural exchange rate $s:d$. Step 2 of the proof will spend the budget in at most $d$ installments of cost at most $d$ each.
\end{remark}

\section{Towards the upper bound}

\subsection{Ordered completion degrees}\label{sec:ordered}

For a basis $B=\{b_1<\cdots<b_n\}$ and $1\le j\le n$, let $I_j(B):=B\setminus\{b_j\}$, the facet obtained by deleting the $j$-th up-step (in left-to-right order). The next lemma supplies a crucial combinatorial accounting: a facet obtained by deleting the $j$-th up-step must have at least $j$ completions.

\begin{figure}[t]
\centering
\begin{tikzpicture}[x=3.2mm,y=2.8mm]
\draw[gray] (0,0) -- (28,0);
\node[left,gray] at (0,0) {\scriptsize $0$};
\draw[dotted,gray] (10,4) -- (28,4);
\node[right,gray] at (28,4) {\scriptsize $\ell=2$};
\draw[dotted,gray] (10,2) -- (28,2);
\node[right,gray] at (28,2) {\scriptsize $\ell=1$};
\draw[dashed,gray] (8,0) -- (8,4);
\node[left,gray] at (8,2) {\scriptsize $h$};
\draw[very thick] (0,0)--(2,2)--(4,4)--(6,2)--(8,4);
\draw[very thick,gray!45!black] (8,4)--(10,6);
\draw[very thick] (10,6)--(12,4)--(14,2)--(16,4)--(18,2)--(20,0)--(22,2)--(24,0)--(26,2)--(28,0);
\node[above left] at (9.2,5.1) {\scriptsize $b_j$};
\fill (5,3) circle (2.4pt);
\fill (9,5) circle (2.4pt);
\fill (11,5) circle (2.4pt);
\fill (13,3) circle (2.4pt);
\node[above right] at (11.5,5.1) {\scriptsize $t_2$};
\node[above right] at (13.5,3.1) {\scriptsize $t_1$};
\end{tikzpicture}
\caption{The ordered-degree lemma at $j=4$, $b_j=5$, $h=H_{b_j-1}=2$. Dots mark the
legal re-insertion positions for the deleted up-step (gray): $b_j$ itself, every
down-step before $b_j$, and the first passage $t_\ell$ to each level
$\ell\in\{1,\dots,h\}$ afterwards, legal because the path stays at height $\ge2$ on
$[b_j,t_\ell)$. Since $h=2j-1-b_j$, this exhibits $1+(b_j-j)+h=j$ completions of
$I_j(B)$. Later down-steps landing on a marked level (such as the second descent to
$\ell=1$) fail the corridor condition and are not legal.}
\label{fig:ordered}
\end{figure}
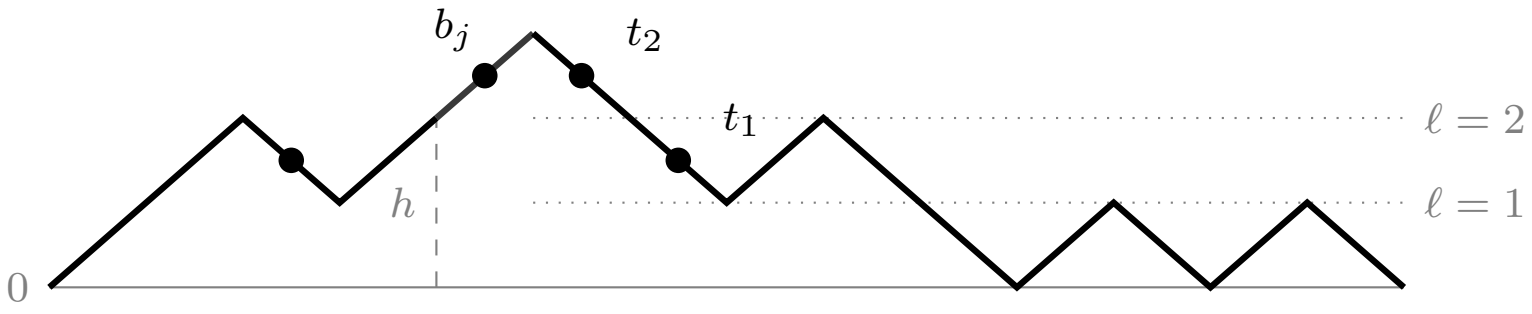

\begin{lemma}[Ordered completion degrees]\label{lem:ordered}
For every $B\in\Dn$ and every $1\le j\le n$,
\begin{equation}\label{eq:ordered}
d\bigl(I_j(B)\bigr)\ \ge\ j.
\end{equation}
\end{lemma}

\begin{proof}
The completions of $I_j(B)$ are obtained by re-inserting one up-step at a position
$p\notin I_j(B)$: either $p=b_j$, which returns $B$ itself, or $p$ is a down-step of
$B$, which becomes an up-step while $b_j$ becomes a down-step. Write $H_k:=H_k(B)$,
and let $h:=H_{b_j-1}$ be the height at which the deleted up-step begins. The first
$b_j-1$ letters of $B$ contain exactly the $j-1$ up-steps $b_1,\dots,b_{j-1}$, so
\begin{equation}\label{eq:hclosed}
h\ =\ (j-1)-\bigl((b_j-1)-(j-1)\bigr)\ =\ 2j-1-b_j.
\end{equation}
We exhibit $j$ legal positions, in three disjoint families.

\emph{The deleted position.} Re-inserting at $p=b_j$ returns $B$: one completion.

\emph{Down-steps before $b_j$.} Moving the up-step from $b_j$ to a down-step
$p<b_j$ raises the height path by $2$ on $[p,b_j)$ and changes it nowhere else, so
the result is again a Dyck word. All $(b_j-1)-(j-1)=b_j-j$ down-steps preceding
$b_j$ are therefore legal.

\emph{First passages after $b_j$.} Moving the up-step from $b_j$ to a position
$p>b_j$ lowers the height path by $2$ on $[b_j,p)$ and changes it nowhere else, so
the move is legal precisely when $H_k\ge2$ for all $b_j\le k<p$. For each level
$\ell\in\{1,\dots,h\}$ let
\[
t_\ell\ :=\ \min\{k>b_j:\ H_k=\ell\},
\]
the first passage to level $\ell$ after the deleted step; it exists because
$H_{b_j}=h+1>\ell$ while $H_{2n}=0<\ell$. By minimality --- consecutive heights
differ by $1$, so the path cannot pass below $\ell$ without first touching it ---
the path stays strictly above $\ell$ on $[b_j,t_\ell)$, i.e.\ $H_k\ge\ell+1\ge2$
there. In particular the letter at position $t_\ell$ is a down-step (the path
enters $\ell$ from above), and re-inserting at $p=t_\ell$ is legal. The positions
$t_1,\dots,t_h$ are pairwise distinct since $H_{t_\ell}=\ell$: this family
contributes $h$ further completions.

Adding the three counts and using \eqref{eq:hclosed},
\[
d\bigl(I_j(B)\bigr)\ \ge\ 1+(b_j-j)+h\ =\ j.\qedhere
\]
\end{proof}

\begin{remark}
Equivalently: for every $B\in\cC_I$, if the element $B\setminus I$ has rank $j$ among the up-steps of $B$, then $j\le d(I)$. A clique of size $d$ can therefore only be entered ``at insertion ranks $\le d$'' --- this is what limits, in the next section, the number of prefix levels at which a given clique can be charged.
\end{remark}

\subsection{One-sided entropy factorization}\label{sec:oneside}

For $0\le s\le n$, let $\cF^U_s$ be the $\sigma$-algebra generated by the \emph{exact prefix ending at the $s$-th up-step}: an atom of $\cF^U_s$ fixes every letter up to and including the position of the $s$-th up-step ($\cF^U_0$ is trivial). Define the \emph{residual entropy at level $s$},
\begin{equation}\label{eq:residual}
R^U_s(f):=\E_\pi\Bigl[\Ent_{\pi(\cdot\mid\cF^U_s)}(f)\Bigr]
\;=\;\cH(f)-\Ent_\pi\bigl(\E_\pi[f\mid\cF^U_s]\bigr),
\end{equation}
the second equality being the chain rule for entropy. Since the $\sigma$-algebras $\cF^U_s$ are increasing in $s$ and conditional expectations onto finer $\sigma$-algebras have larger entropy, $s\mapsto R^U_s(f)$ is nonincreasing.

Quite naturally, we use the entropy contraction theorem for matroids of Cryan, Guo and Mousa \cite{CGM}. If a basis of a rank-$r$ matroid is sampled uniformly and one of its $r$ elements is deleted uniformly at random, producing a random facet $J$, then for every $g\ge0$,
\begin{equation}\label{eq:cgm}
\Ent(g)\ \le\ r\;\E\bigl[\Ent(g\mid J)\bigr],
\end{equation}
where $\Ent(g\mid J)$ is the entropy of $g$ under the uniform measure on the completions of $J$. This is the level-to-level entropy contraction for homogeneous strongly log-concave measures; it applies to the uniform measure on the bases of \emph{every} matroid, hence to every matroid minor.

\begin{proposition}[One-sided factorization]\label{prop:oneside}
For every strictly positive density $f$,
\begin{equation}\label{eq:oneside}
\boxed{\ \sum_{s=0}^{n-1}R^U_s(f)\ \le\ \cD_n(f).\ }
\end{equation}
\end{proposition}

\begin{proof}
\emph{Step 1: conditioning on an atom leaves a matroid minor.}
Fix $s$ and an atom $A$ of $\cF^U_s$. On $A$, the membership status (up-step or not) of every position up to the $s$-th up-step is fixed; the set of valid completions is the set of ways to choose the remaining $n-s$ up-steps so that \eqref{eq:catalan} holds. These are precisely the bases of a minor of the Catalan matroid (contract the chosen prefix positions, delete the rejected ones), a matroid of rank $n-s$; and $\pi(\cdot\mid A)$ is uniform on them.

\emph{Step 2: apply entropy contraction inside the atom.}
Apply \eqref{eq:cgm} to this minor. For a facet $J$ of the minor let $\cC_A(J)\subseteq A$ be its completion fiber inside $A$ and $d_A(J):=|\cC_A(J)|$. The probability that deleting a uniform remaining up-step of a uniform completion produces $J$ is $d_A(J)/\bigl((n-s)\,|A|\bigr)$, so the factor $n-s$ in \eqref{eq:cgm} cancels:
\begin{equation}\label{eq:atomineq}
\Ent_A(f)\ \le\ \frac1{|A|}\sum_J d_A(J)\,\Ent_{\cC_A(J)}(f).
\end{equation}
Multiplying by $|A|/M$ and summing over atoms yields
\begin{equation}\label{eq:presum}
R^U_s(f)\ \le\ \frac1M\sum_A\sum_J d_A(J)\,\Ent_{\cC_A(J)}(f).
\end{equation}

\emph{Step 3: reindex the fibers by global facets.}
A pair $(A,J)$ determines the global facet $I=(\text{prefix up-steps of }A)\cup J$ of the Catalan matroid, and the fiber is
\[
\cC_A(J)=S_s(I):=\bigl\{B\in\cC_I:\ \rk_B(B\setminus I)>s\bigr\},
\]
where $\rk_B(x)$ is the rank of $x$ among the up-steps of $B$. Indeed, writing $i_1<\cdots<i_{n-1}$ with $i_0:=0$ for the elements of $I$: a completion $B=I\cup\{x\}$ has $\rk_B(x)>s$ exactly when $x>i_s$, which is exactly the condition that the prefix of $B$ through its $s$-th up-step agrees with the atom determined by $i_1,\dots,i_s$. Distinct pairs $(A,J)$ give distinct facets $I$, so \eqref{eq:presum} becomes
\begin{equation}\label{eq:reindexed}
R^U_s(f)\ \le\ \frac1M\sum_I |S_s(I)|\,\Ent_{S_s(I)}(f).
\end{equation}

\emph{Step 4: each clique is charged at most $d$ times, at cost at most $d$.}
Fix $I$ and put $d=d(I)$. If $B\in\cC_I$ has insertion rank $j=\rk_B(B\setminus I)$, then $I=I_j(B)$ and Lemma~\ref{lem:ordered} gives $j\le d$. Hence $S_s(I)=\varnothing$ for $s\ge d$: the clique $\cC_I$ appears in \eqref{eq:reindexed} at no more than $d$ prefix levels $s=0,1,\dots,d-1$. At each such level, Lemma~\ref{lem:subset} bounds its contribution:
\[
|S_s(I)|\,\Ent_{S_s(I)}(f)\ \le\ d\,\Ent_{\cC_I}(f).
\]
Summing over $s$,
\begin{equation}\label{eq:dsquared}
\sum_{s=0}^{n-1}|S_s(I)|\,\Ent_{S_s(I)}(f)\ \le\ d^2\,\Ent_{\cC_I}(f).
\end{equation}
Summing \eqref{eq:reindexed} over $s$, then applying \eqref{eq:dsquared} and the budget bound \eqref{eq:budget}, gives \eqref{eq:oneside}.
\end{proof}

The reverse--complement map (read the word backwards and exchange $U\leftrightarrow D$) is an automorphism of $\Dn$ preserving $\pi$ and the legal-edge graph. Let $\cF^D_s$ reveal the suffix beginning at the $s$-th down-step \emph{counted from the right}, and define $R^D_s$ analogously. Then, by symmetry,
\begin{equation}\label{eq:onesideD}
\sum_{s=0}^{n-1}R^D_s(f)\ \le\ \cD_n(f).
\end{equation}

\begin{remark}[Why this is the right accounting]
For a facet with $d$ completions, Lemma~\ref{lem:ordered} says none of its completions can be inserted later than the $d$-th up-step, so the clique contributes to at most $d$ prefix levels; each level costs at most $d$ times the entropy of the full clique; and Lemma~\ref{lem:clique} supplies exactly a $d^2$ budget. Large cliques are charged many times but hold quadratically large budgets --- this is where the factor $n$ that is lost in a naive worst-edge comparison is recovered.
\end{remark}

\subsection{Revealing both ends}\label{sec:bothends}

Assume $n\ge16$ and put
\begin{equation}\label{eq:m}
m:=\Bigl\lfloor\frac n8\Bigr\rfloor .
\end{equation}
Since $s\mapsto R^U_s(f)$ is nonincreasing, $\sum_{s=0}^{n-1}R^U_s(f)\ge(m+1)R^U_m(f)$, and similarly on the right. Adding \eqref{eq:oneside} and \eqref{eq:onesideD},
\begin{equation}\label{eq:twosided}
2\,\cD_n(f)\ \ge\ (m+1)\bigl(R^U_m(f)+R^D_m(f)\bigr).
\end{equation}

Let $X$ be the exact prefix ending at the $m$-th up-step, and let $Y$ be the reverse--complement of the exact suffix beginning at the $m$-th down-step counted from the right. (Since $4m\le n/2$, these two windows never overlap.) Put
\begin{equation}\label{eq:HXY}
\cH_X:=\Ent_\pi\bigl(\E[f\mid X]\bigr),\qquad
\cH_Y:=\Ent_\pi\bigl(\E[f\mid Y]\bigr),
\end{equation}
so that by \eqref{eq:residual},
\begin{equation}\label{eq:RHrel}
R^U_m(f)+R^D_m(f)=2\,\cH(f)-\cH_X-\cH_Y .
\end{equation}
The task of the next three sections is the \emph{two-ended entropy bound}
\begin{equation}\label{eq:goal}
\cH_X+\cH_Y\ \le\ \tfrac32\,\cH(f)+C\log(en),
\end{equation}
which asserts that the two ends carry almost no common information: if $X$ and $Y$ were exactly independent under $\pi$, subadditivity would give \eqref{eq:goal} with constant $1$ in place of $3/2$ and no error term.

\begin{figure}[t]
\centering
\begin{tikzpicture}[x=3.0mm,y=3.0mm]
\fill[gray!14] (0,-0.4) rectangle (8,6.4);
\fill[gray!14] (32,-0.4) rectangle (40,6.4);
\draw[->,gray] (0,0) -- (41,0);
\draw[very thick] (0,0)--(1,1)--(2,2)--(3,1)--(4,2)--(5,3)--(6,2)--(7,3)--(8,4);
\draw[thick,gray!70!black] (8,4)--(9,3)--(10,4)--(11,5)--(12,4)--(13,3)--(14,4)--(15,3)
  --(16,2)--(17,3)--(18,2)--(19,3)--(20,4)--(21,3)--(22,2)--(23,3)--(24,2)--(25,3)
  --(26,2)--(27,3)--(28,4)--(29,3)--(30,4)--(31,3)--(32,4);
\draw[very thick] (32,4)--(33,3)--(34,2)--(35,3)--(36,2)--(37,1)--(38,2)--(39,1)--(40,0);
\draw[dashed,gray] (8,0)--(8,6.2);
\draw[dashed,gray] (32,0)--(32,6.2);
\node[below] at (4,-0.7) {\footnotesize $X$};
\node[below] at (20,-0.7) {\footnotesize bridge};
\node[below] at (36,-0.7) {\footnotesize $Y$};
\draw[<->] (9.4,0.1) -- (9.4,3.9);
\node[right] at (9.5,2.2) {\footnotesize $h$};
\draw[<->] (30.6,0.1) -- (30.6,3.9);
\node[left] at (30.5,2.2) {\footnotesize $k$};
\end{tikzpicture}
\caption{The two-ended reveal. The prefix $X$ ending at the $m$-th up-step and the
mirrored suffix $Y$ beginning at the $m$-th down-step from the right are revealed, with
$m=\lfloor n/8\rfloor$. The two ends interact only through the bridge joining their inner
boundary heights $h$ and $k$: the correlation ratio obeys
$\log\cR\le C\log(en)+(h^2+k^2)/(3n)$, while
$\E_\pi e^{h^2/n}$ and $\E_\pi e^{k^2/n}$ grow at most polynomially
in $n$ (Lemma~\ref{lem:height}).}
\label{fig:twoends}
\end{figure}
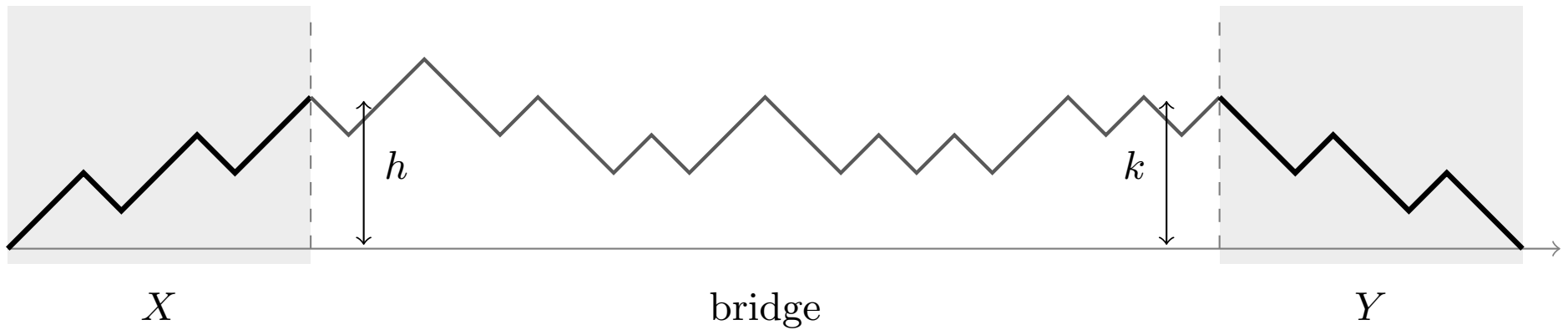

\subsection{Counting the middle bridge}\label{sec:bridge}

Suppose the prefix $X=x$ ends at height $h$ and $Y=y$ ends at height $k$ (heights of the two inner boundaries). Set
\begin{equation}\label{eq:qN}
q:=n-m,\qquad N:=n-2m\ \ge\ \tfrac{3n}4 .
\end{equation}

\begin{lemma}[Ballot and bridge counts]\label{lem:counts}
Let $B_q(h)$ be the number of nonnegative lattice paths with $q$ up-steps and $q+h$ down-steps from height $h$ to height $0$, and let $G_N(h,k)$ be the number of nonnegative paths with $N+k$ up-steps and $N+h$ down-steps from height $h$ to height $k$. Then
\begin{align}
B_q(h)&=\frac{h+1}{q+h+1}\binom{2q+h}{q},\label{eq:ballot}\\
G_N(h,k)&=\binom{2N+h+k}{N+k}-\binom{2N+h+k}{N+h+k+1},\label{eq:bridgecount}
\end{align}
and consequently
\begin{equation}\label{eq:marginals}
\pi_X(x)=\frac{B_q(h)}{C_n},\qquad
\pi_Y(y)=\frac{B_q(k)}{C_n},\qquad
\pi_{XY}(x,y)=\frac{G_N(h,k)}{C_n}.
\end{equation}
\end{lemma}

\begin{proof}
After the prefix $x$ there remain $q$ up-steps and $q+h$ down-steps, and the completion must stay nonnegative; reflection at the first visit to $-1$ maps the bad paths bijectively to paths from $-h-2$ to $0$, giving
$B_q(h)=\binom{2q+h}{q}-\binom{2q+h}{q+h+1}$, which simplifies to \eqref{eq:ballot}. The middle segment contains $N+k$ up-steps and $N+h$ down-steps and moves from height $h$ to height $k$; the same reflection gives \eqref{eq:bridgecount}. The identities \eqref{eq:marginals} follow by counting completions.
\end{proof}

Define the \emph{stationary correlation ratio}
\begin{equation}\label{eq:Rdef}
\cR(x,y):=\frac{\pi_{XY}(x,y)}{\pi_X(x)\,\pi_Y(y)} ,
\end{equation}
which would be identically $1$ if $X$ and $Y$ were independent.

\subsection{A quantitative two-end correlation bound}\label{sec:corr}

Let $\bar\pi$ be the uniform measure on all \emph{balanced} words ($n$ up-steps, $n$ down-steps, no positivity constraint). Under $\bar\pi$ the analogous quantities are pure binomials:
\[
\bar\pi_X(x)=\frac{\binom{2q+h}{q}}{\binom{2n}{n}},\qquad
\bar\pi_{XY}(x,y)=\frac{\binom{2N+h+k}{N+k}}{\binom{2n}{n}} .
\]
Since $C_n=\binom{2n}n/(n+1)$,
\begin{equation}\label{eq:pibarcomp}
\frac{\pi_X(x)}{\bar\pi_X(x)}=\frac{(n+1)(h+1)}{q+h+1}\ \ge\ 1,
\qquad
\pi_{XY}(x,y)\ \le\ (n+1)\,\bar\pi_{XY}(x,y),
\end{equation}
the first inequality because $q+h+1\le n+h+1\le(n+1)(h+1)$, the second because dropping the positivity constraint on the bridge only increases the count. Therefore
\begin{equation}\label{eq:RtobarR}
\cR(x,y)\ \le\ (n+1)\,\overline{\cR}(h,k),
\qquad
\overline{\cR}(h,k):=
\frac{\binom{2n}{n}\binom{2N+h+k}{N+k}}{\binom{2q+h}{q}\binom{2q+k}{q}} .
\end{equation}

\begin{lemma}[Balanced two-end correlation]\label{lem:corr}
There is an absolute constant $C$ such that, whenever $N\ge 3n/4$,
\begin{equation}\label{eq:corrbound}
\log\overline{\cR}(h,k)\ \le\ C+\frac{hk}{2N+1} .
\end{equation}
\end{lemma}

\begin{proof}
Write $F(h,k):=\log\overline{\cR}(h,k)$ and let $\Delta_h,\Delta_k$ denote forward differences. Only the middle binomial couples $h$ and $k$, and
\[
\begin{aligned}
\Delta_k\log\binom{2N+h+k}{N+k}&=\log\frac{2N+h+k+1}{N+k+1},\\
\Delta_h\Delta_k F&=\log\Bigl(1+\frac1{2N+h+k+1}\Bigr)\le\frac1{2N+1}.
\end{aligned}
\]
On the boundary $k=0$,
\[
\Delta_hF(h,0)=\log\frac{(2N+h+1)(q+h+1)}{(N+h+1)(2q+h+1)}\ \le\ 0,
\]
because the denominator exceeds the numerator by exactly $m(h+1)\ge0$ (using $q=N+m$). By symmetry $\Delta_kF(0,k)\le0$. Summing the mixed differences over the rectangle $[0,h)\times[0,k)$ and the boundary increments,
\[
F(h,k)\ \le\ F(0,0)+\frac{hk}{2N+1}.
\]
Finally $F(0,0)=\log\bigl[\binom{2n}n\binom{2N}N/\binom{2q}q^2\bigr]$; since $n+N-2q=0$, the standard estimate $\binom{2r}r$ is of order $4^r/\sqrt r$ gives $F(0,0)\le\log\bigl(Cq/\sqrt{nN}\bigr)\le C$, using $N\ge3n/4$.
\end{proof}

Combining \eqref{eq:RtobarR} and Lemma~\ref{lem:corr} with $2hk\le h^2+k^2$ and $2(2N+1)\ge3n$:
\begin{equation}\label{eq:Rfinal}
\boxed{\ \log\cR(x,y)\ \le\ C\log(en)+\frac{h^2+k^2}{3n}.\ }
\end{equation}

\subsection{Typical boundary heights are small}\label{sec:height}

Let $H=H(X)$ be the height at the end of the prefix $X$ (the height after the $m$-th up-step) under the stationary measure $\pi$, and let $K$ be the analogous right boundary height.

\begin{lemma}[Exponential moments of the boundary heights]\label{lem:height}
There is an absolute constant $C$ with
\begin{equation}\label{eq:expmom}
\log\E_\pi\exp\bigl(H^2/n\bigr)\ \le\ C\log(en),
\end{equation}
and the same bound for $K$.
\end{lemma}

\begin{proof}
For integers $1\le u\le m$, if $H\ge u$ then the $m$-th up-step occurs at position $2m-u$ or earlier, so the first $2m-u$ positions contain at least $m$ up-steps. Under the uniform \emph{balanced} measure, the number of up-steps among the first $2m-u$ positions is hypergeometric with mean $m-u/2$, and Hoeffding's inequality for sampling without replacement \cite{Hoe} gives
\[
\Pr_{\mathrm{bal}}(H\ge u)\ \le\ \exp\Bigl(-\frac{u^2}{4m}\Bigr).
\]
A uniformly balanced word is Dyck with probability exactly $1/(n+1)$, so $\Pr_\pi(H\ge u)\le(n+1)e^{-u^2/4m}$. By summation by parts,
\[
\E_\pi e^{H^2/n}
\le 1+(n+1)\sum_{u\ge1}\exp\Bigl(\frac{u^2}n-\frac{u^2}{4m}\Bigr)
\le 1+(n+1)\sum_{u\ge1}e^{-u^2/n}
= 1+O\bigl((n+1)\sqrt n\bigr),
\]
where we used $m\le n/8$, i.e.\ $\frac1{4m}\ge\frac2n$. Taking logarithms proves \eqref{eq:expmom}; the bound for $K$ follows by reverse--complement symmetry.
\end{proof}

\section{The Upper Bound}

\subsection{A defective modified log-Sobolev inequality}\label{sec:mlsi}

Let $\mu=f\pi$ and let $\mu_X,\mu_Y,\mu_{XY}$ be its marginals under the maps $x\mapsto X,Y,(X,Y)$. Then $\cH_X=\KL(\mu_X\Vert\pi_X)$ and $\cH_Y=\KL(\mu_Y\Vert\pi_Y)$.

\begin{lemma}[Two-ended entropy bound]\label{lem:twoended}
There is an absolute constant $C$ such that
\begin{equation}\label{eq:twoended}
\boxed{\ \cH_X+\cH_Y\ \le\ \tfrac32\,\cH(f)+C\log(en).\ }
\end{equation}
\end{lemma}

\begin{proof}
Expanding logarithms,
\[
\KL(\mu_{XY}\Vert\pi_X\otimes\pi_Y)
=I_\mu(X;Y)+\cH_X+\cH_Y
=\KL(\mu_{XY}\Vert\pi_{XY})+\E_\mu\log\cR(X,Y),
\]
where $I_\mu(X;Y)\ge0$ is the mutual information. Hence
\begin{equation}\label{eq:assembly}
\cH_X+\cH_Y\ \le\ \KL(\mu_{XY}\Vert\pi_{XY})+\E_\mu\log\cR(X,Y)
\ \le\ \cH(f)+\E_\mu\log\cR(X,Y),
\end{equation}
using the data-processing inequality $\KL(\mu_{XY}\Vert\pi_{XY})\le\KL(\mu\Vert\pi)=\cH(f)$.

To bound the correlation term, use the variational (Donsker--Varadhan) inequality $\E_\alpha\varphi\le\KL(\alpha\Vert\beta)+\log\E_\beta e^\varphi$ with $\varphi=H^2/n$, $\alpha=\mu_X$, $\beta=\pi_X$, together with Lemma~\ref{lem:height}:
\begin{equation}\label{eq:DV}
\E_{\mu_X}\frac{H^2}n\ \le\ \cH_X+C\log(en),
\qquad
\E_{\mu_Y}\frac{K^2}n\ \le\ \cH_Y+C\log(en).
\end{equation}
Now \eqref{eq:Rfinal} and \eqref{eq:DV} give
\[
\E_\mu\log\cR(X,Y)\ \le\ C\log(en)+\frac13\bigl(\cH_X+\cH_Y\bigr)+C\log(en).
\]
Substituting into \eqref{eq:assembly} and absorbing the factor $\tfrac13(\cH_X+\cH_Y)$ into the left side yields \eqref{eq:twoended}.
\end{proof}

By \eqref{eq:RHrel} and Lemma~\ref{lem:twoended},
\begin{equation}\label{eq:Rlower}
R^U_m(f)+R^D_m(f)\ \ge\ \tfrac12\,\cH(f)-C\log(en),
\end{equation}
and combining with \eqref{eq:twosided} and $m+1\ge n/8$ proves the central functional inequality.

\begin{proposition}[Defective MLSI]\label{prop:mlsi}
There are absolute constants $c,C>0$ such that for every strictly positive density $f$,
\begin{equation}\label{eq:mlsi}
\boxed{\ \cD_n(f)\ \ge\ c\,n\,\cH(f)-C\,n\log(en).\ }
\end{equation}
In particular, for a sufficiently large absolute constant $A$: whenever $\cH(f)\ge A\log(en)$,
\begin{equation}\label{eq:mlsiclean}
\cD_n(f)\ \ge\ c'\,n\,\cH(f)
\end{equation}
for an absolute $c'>0$. (One may take $c=1/32$ after adjusting $C$; the small values $n<16$ are absorbed into the constants.)
\end{proposition}

\subsection{Entropy decay, warm start, and mixing}\label{sec:mixing}

\subsubsection{Continuous time: entropy decay}

Consider the continuous-time semigroup $S_t:=e^{t(P_n-I)}=e^{-tL_n/N_n}$ and let $f_t:=S_tf_0$ be the evolved density. The standard dissipation identity reads
\begin{equation}\label{eq:dissipation}
-\frac{d}{dt}\,\cH(f_t)=\frac1{N_n}\,\cD_n(f_t).
\end{equation}
The legal-transposition graph is connected: whenever a $D$ precedes a later $U$, swapping that pair raises all intervening heights and is always legal, and repeating such swaps reaches $U^nD^n$. Hence $f_t>0$ for every $t>0$, and \eqref{eq:dissipation} may be integrated from an arbitrarily small positive time and continued to $t=0$ by continuity of $t\mapsto\cH(f_t)$.

Start from a point mass, so that
\begin{equation}\label{eq:H0}
\cH(f_0)=\log C_n\ \le\ n\log4 .
\end{equation}
While $\cH(f_t)\ge A\log(en)$, Proposition~\ref{prop:mlsi} and \eqref{eq:dissipation} give
\[
-\frac{d}{dt}\cH(f_t)\ \ge\ \frac{c'n}{n(2n-1)}\,\cH(f_t)\ \ge\ \frac{c''}{n}\,\cH(f_t),
\]
so the entropy decays exponentially with rate $c''/n$. Starting from level $n\log4$ and stopping at level $A\log(en)$, the first time $T_1$ with $\cH(f_{T_1})\le A\log(en)$ satisfies
\begin{equation}\label{eq:T1}
T_1\ \le\ C\,n\log(en).
\end{equation}

\subsubsection{From logarithmic entropy to a polynomial warm start}

Fix $\eta=1/32$, write $f=f_{T_1}$, and put
\begin{equation}\label{eq:K}
K:=\exp\Bigl(1+\frac{\cH(f)}\eta\Bigr)\ \le\ (en)^{C},
\qquad
E:=\{x:\ f(x)>K\}.
\end{equation}
With $\phi(u)=u\log u-u+1\ge0$ we have $\E_\pi\phi(f)=\cH(f)$, while on $E$,
\[
\phi(f)\ \ge\ f\,(\log K-1)=f\cdot\frac{\cH(f)}\eta ,
\]
whence $\mu(E)=\E_\pi[f\mathbf 1_E]\le\eta$ for $\mu:=f\pi$ (the case $\cH(f)=0$ being trivial). Let
\[
\widetilde\mu:=\mu(\cdot\mid E^c),\qquad g:=\frac{d\widetilde\mu}{d\pi}=\frac{f\,\mathbf 1_{E^c}}{\mu(E^c)} .
\]
Then $\|g\|_\infty\le K/(1-\eta)$ and
\begin{equation}\label{eq:chi2}
\chi^2(\widetilde\mu\Vert\pi)\ \le\ \|g\|_\infty-1\ \le\ (en)^{C} .
\end{equation}

\subsection{Completion with a Spectral Bound}

By Theorem~\ref{thm:gapintro} (proved in Appendix~\ref{app:gap}), the spectral gap of the generator $P_n-I=-L_n/N_n$ satisfies
\begin{equation}\label{eq:lambdan}
\lambda_n=\frac{\gap(L_n)}{N_n}\ \ge\ \frac{n/3}{n(2n-1)}=\frac1{3(2n-1)}\ \ge\ \frac cn .
\end{equation}
By $L^2(\pi)$-contraction, $\chi^2(\widetilde\mu S_t\Vert\pi)\le e^{-2\lambda_nt}\chi^2(\widetilde\mu\Vert\pi)$, so after a further time $T_2\le Cn\log(en)$, the $\chi^2$ distance can be made smaller than a suitable constant, and also noting that (the square of) the  total variation distance is dominated by the $\chi^2$, we arrive at 
$\|\widetilde\mu S_{T_2}-\pi\|_{\TV}\le\eta$, by choosing the appropriate constants $c, C >0$.
Since conditioning removes exactly the mass of $E$, $\|\mu-\widetilde\mu\|_{\TV}=\mu(E)\le\eta$, and total-variation distance is nonincreasing under $S_{T_2}$. Assembling,
\[
\|\mu S_{T_2}-\pi\|_{\TV}\ \le\ \|\widetilde\mu S_{T_2}-\pi\|_{\TV}+\|\mu S_{T_2}-\widetilde\mu S_{T_2}\|_{\TV}
\ \le\ 2\eta\ =\ \tfrac1{16}.
\]
Since the start was an arbitrary point mass, we have proved
\begin{equation}\label{eq:cont}
\boxed{\ t^{\mathrm{cont}}_{\mathrm{mix}}(1/16)\ \le\ C\,n\log(en).\ }
\end{equation}

\subsection{From continuous to discrete time}\label{sec:disc}

The chain is uniformly lazy. A nontrivial legal swap can involve neither the first coordinate (the first letter is forced to be $U$) nor the last (swapping the final $D$ with an earlier $U$ would drive the height at time $2n-1$ to $-1$). Hence a non-loop proposal exchanges one of at most $n-1$ interior up-steps with one of at most $n-1$ interior down-steps, and
\begin{equation}\label{eq:lazy}
1-P_n(x,x)\ \le\ \frac{(n-1)^2}{n(2n-1)}\ <\ \frac12 .
\end{equation}
Thus $Q_n:=2P_n-I$ is a stochastic matrix and $P_n=(I+Q_n)/2$ is the lazy version of $Q_n$; moreover $e^{t(P_n-I)}=e^{(t/2)(Q_n-I)}$. To transfer the upper bound to discrete time, we use
\cite[Theorem~20.3(ii) and Lemma~20.4]{LP}. Combining with \eqref{eq:cont},
\[
\mix^{(n)}(1/4)\ \le\ C\,n\log(en),
\]
and the finitely many cases $n<16$ are absorbed into the constant. For a general fixed $\varepsilon'$ the upper bound follows by the standard inequality $d(t+s)\le2d(t)d(s)$, where
$d(t):=\max_x\|P_n^t(x,\cdot)-\pi\|_{\mathrm{TV}}$, and the lower bound was proved in Proposition~\ref{prop:lower}. This completes the proof of Theorem~\ref{thm:main}. \qed

\section{Concluding remarks}\label{sec:concl}

\begin{enumerate}[label=(\arabic*),leftmargin=2.2em]
\item \emph{Sharp constant and cutoff.} The lower bound identifies the constant $\tfrac12$ in front of $n\log n$ for the extremal start $U^nD^n$, while the upper-bound constant has not been optimized. It is natural to expect the chain to exhibit total-variation cutoff; identifying the cutoff location is open.
\item \emph{The exact spectral gap.}\label{rem:exactgap} Proposition~\ref{prop:gapupper} gives $\gap(L_n)\le n$ for every $n$, attained by the explicit clone-odd eigenfunction $\psi$. In the other direction numerical computations support $\gap(L_n)=n$ for every $n\le19$: by direct diagonalization of $L_n$ for $n\le12$, and for $13\le n\le19$ through the identity $\gap(L_n)=\min\{n,\ \gap(\cN_{0,n-1})\}$, valid for $n\ge3$, furnished by the clone-sector decomposition \eqref{eq:sectors} together with the exact quotient \eqref{eq:quotient}, testing numerically whether $\gap(\cN_{0,m})\ge m+1$ for $m\le18$. These computations are evidence, not an all-rank proof, and the mixing theorem does not rely on them. We conjecture that $\gap(L_n)=n$ for all $n\ge2$. By \eqref{eq:quotient} this is equivalent to $\gap(\cN_{0,m})\ge m+1$ for all $m$, and, via the heat-bath comparison of Lemma~\ref{lem:heatbath}, would follow from
\[
Q_{0,m}\ \succeq\ \frac{m+1}4\,(I-\Pi_{\mathrm{const}}) ,
\]
where $\Pi_{\mathrm{const}}$ projects onto constant functions.
\item \emph{Beyond the Catalan matroid.} The two-ended entropy factorization uses the lattice-path structure only through the ordered-degree bound of Lemma~\ref{lem:ordered} and the bridge estimates of Section~\ref{sec:bridge}; it would be interesting to extend it to other lattice path matroids \cite{CTY} and to constrained particle systems with long-range exchanges.
\end{enumerate}

\appendix

\section{Spectral gap}\label{app:gap}

A simple test function establishes  the upper bound on the spectral gap in Theorem~\ref{thm:gapintro}. (This could very well be the exact gap!)

\begin{proposition}[Upper bound for the gap]\label{prop:gapupper}
Let block $B_1 = \{2,3\}$ refer to the positions $2$ and $3$ of a Dyck path, and let $\tau_1$ denote the involution of $\{U,D\}^{2n}$ interchanging the two coordinates in $B_1$. Now let $\psi(x):=+1$ for a Dyck path $x$ if its block reads $UD$, $-1$ if it reads $DU$, and $0$ if it reads $UU$. Then
\[
L_n\psi=n\,\psi ,
\]
so $\psi$ is an eigenfunction of $L_n$ with eigenvalue $n$, and $\gap(L_n)\le n$ for every $n\ge2$.
\end{proposition}

\begin{proof}
The block cannot read $DD$ because the first letter is $U$. Both $\psi$ and $L_n\psi$ are odd under $\tau_1$, so both vanish on $UU$ and it is enough to check the identity on $UD$. Swapping the two letters of the block contributes $2\psi(x)$. Its up-step cannot be swapped with a down-step after the block: doing so would lower the height at time $3$ from $1$ to $-1$. Its down-step can be swapped with any of the $n-2$ later up-steps, since those moves raise the path. Each produces $UU$ and contributes $\psi(x)$. The forced first letter cannot move, and swaps disjoint from the block do not change $\psi$. Thus $(L_n\psi)(x)=n\psi(x)$. The function $\psi$ is nonzero and orthogonal to constants by oddness, proving the gap upper bound.
\end{proof}

The mixing proof uses the spectral gap to finish the argument from a warm
start. For that step, any lower bound of order $n$ on $\gap(L_n)$ is
enough. Here we first prove such a (simpler) lower bound, and then we prove a sharper 
bound Theorem~\ref{thm:gapintro} in a following section.

\


\subsection{A simpler linear spectral gap for Dyck transpositions}

Let $\mathcal D_n$ be the set of  Dyck  paths from zero to zero (nonnegative) with
$n$ up-steps and $n$ down-steps. Give each swap of opposite steps
that stays in $\mathcal D_n$ rate one. Let $L_n$ be the resulting
Laplacian. For $M=|\mathcal D_n|$, write
\[
 \Energy(f)=\frac1M\sum_{\{x,y\}\,\text{legal edge}}(f(x)-f(y))^2,
 \qquad
 \gap(L_n)=\min_{f\\ : \  \mathrm{nonconstant}}\frac{\Energy(f)}{\Var(f)}.
\]
Path variances and expectations use the uniform law.

\begin{theorem}
For every $n\ge2$, $n/12\le\gap(L_n)\le n$.
\end{theorem}

Swaps control the variance left after revealing either end.
The ends are weakly correlated, so they cannot both explain most of
the same variance.

\subsubsection{Swaps pay for the variance left after a reveal}

Fixing a prefix leaves a uniform matroid basis of remaining up-steps.
If $J$ is obtained by deleting a uniform element from a uniform
rank-$r$ basis ($r\ge1$), then for any function $f$ of the basis,
\begin{equation}\label{eq:deletion}
  \Var(f)\le r\,\E\Var(f\mid J).
\end{equation}
Section~\ref{sec:matroid} proves both facts.

For each set $T$ of $n-1$ up-step positions, let $C_T$ consist of all
paths obtained by adding one up-step to $T$. Every legal edge belongs
to exactly one such group. Expanding the squared differences over its
edges gives the energy formula below, where $V(F)$ is the spread
around the mean $\bar f_F$ of a family $F$ and $V(\varnothing)=0$:
\begin{equation}\label{eq:cliques}
 V(F)=\sum_{w\in F}(f(w)-\bar f_F)^2,\qquad
 \Energy(f)=\frac1M\sum_T |C_T|\,V(C_T).
\end{equation}

Put $m=\lfloor n/4\rfloor$. Let $X$ be the prefix through the $m$-th
up-step, and $Y$ the suffix through the $m$-th down-step counted from
the right. When $m=0$, both reveals are empty.

Let $A_x=\{X=x\}$. After fixing $x$, delete one of the $n-m$ up-steps
beyond the prefix. If $T$ is the resulting set of up-steps, its allowed
completions within $A_x$ form $F_{T,x}=C_T\cap A_x$. We count only sets
$T$ containing the fixed up-steps. Each completion gives one way to
obtain $T$, so its probability is $|F_{T,x}|/((n-m)|A_x|)$.
The factor $n-m$ cancels in \eqref{eq:deletion}, giving
\[
 |A_x|\Var(f\mid X=x)\le \sum_T V(F_{T,x}).
\]

For a set $T$ used in the sum, write a down-step at each position
outside $T$. Its word never goes below $-2$. An insertion at or before
the first visit to $-1$ raises all subsequent heights by two; a later
insertion leaves that negative height unchanged. There is one more
down-step than up-step through the first visit. Since an allowed
insertion comes after the first $m$ up-steps, $|C_T|\ge m+1$.

For a fixed $T$, the subgroups for different $x$ are disjoint, so
$\sum_xV(F_{T,x})\le V(C_T)$: testing each spread with the full group's
mean can only increase it. Averaging over $x$ and using \eqref{eq:cliques}
gives
\[
 \E\Var(f\mid X)\le\frac1M\sum_{T:\,|C_T|\ge m+1}V(C_T)
 \le \frac{\Energy(f)}{m+1}.
\]
Reversal and interchange of up- and down-steps gives the same bound
for $Y$, so
\begin{equation}\label{eq:ends}
  (m+1)\bigl(\E\Var(f\mid X)+\E\Var(f\mid Y)\bigr)\le 2\Energy(f).
\end{equation}

\subsubsection{The two ends carry different information}

Suppose $m>0$, and set $a=2m$ and $b=2n-a$. The $m$-th up-step occurs
within the first $a$ steps; otherwise the path would go below zero.
The right reveal likewise lies within the last $a$ steps. The
height process $H_i$ is Markov in the position $i$, because only the
current height constrains the legal continuations. For functions $u$
of $X$ and $v$ of $Y$, this gives
\begin{equation}\label{eq:height-cov}
 \E[uv]=\E\bigl[\E[u\mid H_a]\E[v\mid H_b]\bigr].
\end{equation}

To see how strongly those heights can be correlated, suppose there
are $r$ steps left and the current height is $h$. There are
$k=(r-h)/2$ up-steps left to place. The number of completions is
$\binom r k-\binom r{k-1}$: reflect the part of each invalid path
through its first visit to $-1$, with $\binom r{-1}=0$. Dividing the
count after an up-step by the current count gives up-step probability
$\frac{h+2}{h+1}\frac{k}{r}$. Thus
\[
  \E[H_{i+1}\mid H_i=h]
  =\left(1-\frac1r\right)h+\frac{r-h}{r(h+1)}.
\]
Run two height processes together, using identical moves once they
meet. Before they meet their order cannot reverse: the heights have
the same parity and each changes by one. The last term above
decreases with $h$, so the expected distance shrinks at each step
by a factor at most $(r-1)/r$. From $a$ to $b$ the product is
\[
 \prod_{i=a}^{b-1}\frac{2n-i-1}{2n-i}=\frac ab\le\frac13 .
\]
The operator $Kg(h)=\E[g(H_b)\mid H_a=h]$ thus shrinks the Lipschitz
constant by a factor at most $1/3$. Reversing and interchanging the
steps exchanges $H_a$ and $H_b$ in law, so $K$ is self-adjoint for
their common law. Applying the Lipschitz bound to each nonconstant
eigenfunction shows that the norm of $K$ on centered functions is
at most $1/3$. By \eqref{eq:height-cov} and conditional
Cauchy--Schwarz, centered functions of the two ends satisfy
\[
 |\E[uv]|\le \tfrac13\sqrt{\E[u^2]\E[v^2]}.
\]
When $m=0$ both reveals are empty, so this inequality is automatic.

Now center $f$ and take $u=\E[f\mid X]$ and $v=\E[f\mid Y]$. By
conditional expectation, Cauchy--Schwarz, and the correlation bound,
\[
  \bigl(\E[u^2+v^2]\bigr)^2
  =\bigl(\E[f(u+v)]\bigr)^2
  \le \E[f^2]\E[(u+v)^2]
  \le \tfrac43\E[f^2]\E[u^2+v^2].
\]
Thus the two ends together explain at most $\tfrac43\Var(f)$.
The law of total variance and \eqref{eq:ends} give
\[
 2\Energy(f)
 \ge (m+1)\bigl(2\Var(f)-\E[u^2+v^2]\bigr)
 \ge \frac{2(m+1)}3\Var(f)\ge \frac n6\Var(f),
\]
as needed for the lower bound.

\subsubsection{The matroid step, from first principles}\label{sec:matroid}

\paragraph{Why the completions form a matroid.}
A matroid is a nonempty family of sets, called independent sets,
closed under taking subsets. It also has an augmentation rule: if one
independent set is smaller than another, it can be enlarged by some
element of the larger set while remaining independent. In particular
all maximal independent sets (the bases) have the same size, the rank.

For Dyck paths, call a set of positions independent if it fills at
most half of every suffix. These constraints are closed under taking
subsets. To check augmentation, let $A,B$ be independent with $B$
larger than $A$, and suppose no element of $B\setminus A$ can be added.
Each candidate lies in a suffix already filled to the allowed
integer limit by $A$. The largest such suffix contains at least as
many elements of $A$ as of $B$; outside it $B$ is contained in $A$.
So $B$ cannot be larger than $A$. The rank is $n$ (take the first $n$
positions), and for a set of $n$ up-steps the suffix constraints are
exactly nonnegativity. Requiring or excluding positions preserves
augmentation on the remaining positions: apply the rule with the
same required positions put back into both sets.

\paragraph{Proof of \eqref{eq:deletion}: two random elements.}
For rank at least two, sample a uniform basis and two distinct
elements $x,y$ in order. Averaging a function of $y$ given $x$ gives
a self-adjoint operator, by symmetry of the pair. We show that every
nonconstant eigenfunction has a nonpositive eigenvalue.

Ignore elements that occur in no basis. Group the remaining elements
into classes: different elements are in the same class if they cannot
occur together. This rule is transitive by augmentation: if two
elements can occur together, at least one can be added to a third
element by itself. Elements from different classes can occur together.
Thus the transition graph of the averaging operator is connected,
and only constants have eigenvalue $1$.

In rank two, all ordered pairs across classes are equally likely.
Thus $\E[g(x)g(y)]$ is a positive multiple of
\[
 \left(\sum_x g(x)\right)^2-\sum_C\left(\sum_{x\in C}g(x)\right)^2 ,
\]
where $C$ runs over the classes. This form is nonpositive on the
hyperplane $\sum_x g(x)=0$. Its only positive direction in the
spectral decomposition is the constant eigenfunction.

For larger rank, sample a third distinct element $z$ in the same
basis. Given $x$, the other elements form a uniform basis of the
matroid obtained by requiring $x$ and then removing it. By induction
on rank, two such elements have nonpositive
covariance for any common function $g$, so
\[
  \E[g(y)g(z)\mid x]\le \bigl(\E[g(y)\mid x]\bigr)^2.
\]
If $g$ is an eigenfunction with eigenvalue $\lambda$, averaging this
inequality and using symmetry between the three elements gives
$\lambda\E[g(x)^2]\le\lambda^2\E[g(x)^2]$. The averaging operator
is a contraction, so $\lambda\le1$, and only constants have
$\lambda=1$. This proves the induction.

\paragraph{Now delete one element.}
For a centered function $g$ of a random element $x$ of the basis $B$,
the mean square of its average over $B$ is at most $\E[g(x)^2]/r$:
expand the square and use the nonpositive covariance of distinct
elements. Thus, for centered $f$, Cauchy--Schwarz gives
\[
  |\E[f\,g(x)]|=|\E[f\,\E[g(x)\mid B]]|
  \le\sqrt{\Var(f)\,\E[g(x)^2]/r}.
\]
Taking $g(x)=\E[f\mid x]$ yields $\Var(\E[f\mid x])\le\Var(f)/r$.

For $r=1$ the deletion leaves nothing and the lemma is immediate.
For $r>1$, choose $x$ uniformly from the remaining set $J$. Equivalently,
choose $x$ uniformly from the basis, then delete one of the others uniformly.
Condition on $x$ and apply the lemma to the basis with $x$ removed,
at rank $r-1$. The element $x$ adds no information once $J$ is known, so
$\E\Var(f\mid x)\le(r-1)\E\Var(f\mid J)$. The law of total variance
now gives $\Var(f)\le(r-1)\E\Var(f\mid J)+\Var(f)/r$.
Rearranging proves the lemma.

\subsection{Clone sectors and the invariant quotient}\label{app:sectors}

For the improved lower bound, cut a uniformly chosen path at a fixed position.
Once the height at that cut is given, the two pieces are independent,
so we can study swaps within each piece separately. A single cut
misses variation that comes from the height itself; summing over all
cuts lets us control the full variance. The pair symmetries then let
us use some of the exchange energy left over from that comparison,
giving the lower bound $(n+6)/3$ for $n\ge3$.

\

For $1\le j\le n-1$ let $B_j:=\{2j,2j+1\}$ and let $\tau_j$ be the involution of $\{U,D\}^{2n}$ interchanging the two coordinates in $B_j$. Each $\tau_j$ preserves $\Dn$: swapping a mixed block $UD\leftrightarrow DU$ at positions $(2j,2j+1)$ only changes the height at time $2j$, which stays nonnegative by parity ($H_{2j-1}$ is odd, hence $\ge1$). Moreover each $\tau_j$ maps legal edges to legal edges bijectively (conjugating a transposition by $\tau_j$ is again a transposition, and the Dyck word property of both endpoints is preserved), so \emph{$\tau_j$ is an automorphism of the legal-edge graph and commutes with $L_n$}. The $\tau_j$ act on disjoint coordinate pairs and commute, so
\begin{equation}\label{eq:sectors}
L^2(\Dn,\pi)=\bigoplus_{J\subseteq[n-1]}\cH_J,
\end{equation}
where $f\in\cH_J$ is odd under $\tau_j$ for $j\in J$ and even under the others, and $L_n$ preserves each sector.

\begin{lemma}[Nontrivial clone sectors]\label{lem:sectors}
For every nonempty $J$,\quad $L_n|_{\cH_J}\succeq n\,I$.
\end{lemma}

\begin{proof}
Fix $j\in J$. Then $f(x)=0$ whenever the letters in $B_j$ agree. If the block is mixed and the entering height is $2r+1$, there are $j-1-r$ earlier down-steps and $n-j-r-1$ later up-steps. Swapping one of those with the opposite letter in the block raises the path and is legal. There are also $2r$ legal swaps between the block's down-step and the last up-step to each of the levels $2,\dots,2r+1$ before the block. After each such up-step, the height stays at least two until the block's down-step, so lowering the intervening heights by two is legal.

These $n-2$ edges from each mixed state go to distinct states where $f$ vanishes. The edge that swaps the block itself joins $f(x)$ to $-f(x)$, and contributes $2f(x)^2$ per mixed state when its energy is divided between its two endpoints. Keeping just these edges gives $\langle f,L_nf\rangle_\pi\ge ((n-2)+2)\|f\|_2^2$.
\end{proof}

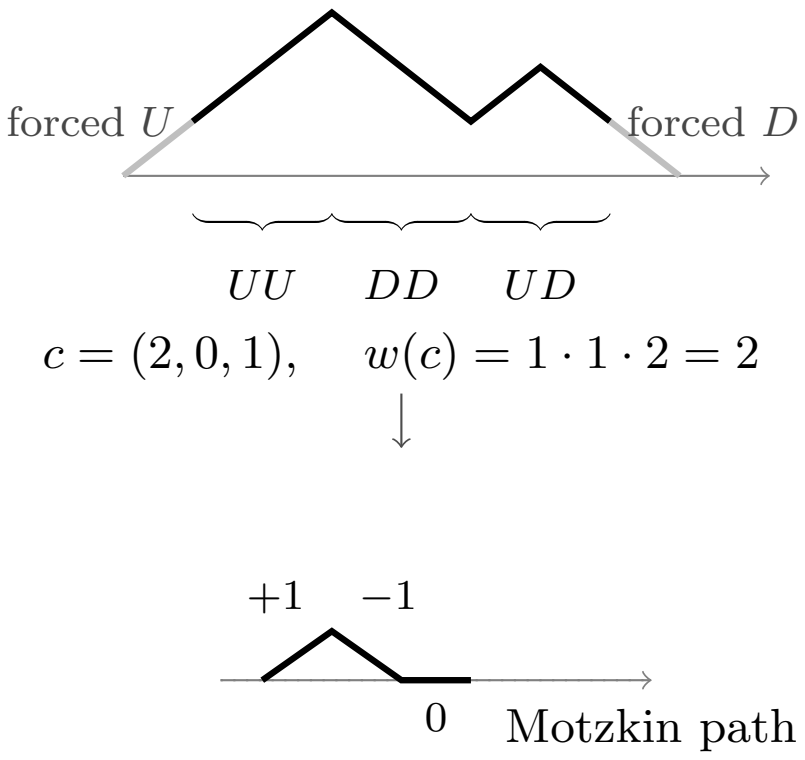
\begin{figure}[t]
\centering
\begin{tikzpicture}[x=4.6mm,y=3.6mm]
\draw[->,gray] (0,0) -- (9.3,0);
\draw[very thick,gray!50] (0,0)--(1,1);
\draw[very thick] (1,1)--(2,2)--(3,3)--(4,2)--(5,1)--(6,2)--(7,1);
\draw[very thick,gray!50] (7,1)--(8,0);
\node[gray!55!black,above left] at (1.05,0.35) {\scriptsize forced $U$};
\node[gray!55!black,above right] at (6.95,0.35) {\scriptsize forced $D$};
\foreach \a/\b/\lab in {1/3/{$UU$}, 3/5/{$DD$}, 5/7/{$UD$}}{
  \draw[decorate,decoration={calligraphic brace,mirror,amplitude=3pt}] (\a,-0.7) -- (\b,-0.7);
  \node[below] at ({(\a+\b)/2},-1.35) {\scriptsize \lab};
}
\node[below] at (4,-2.5) {\footnotesize $c=(2,0,1)$, \quad $w(c)=1\cdot1\cdot2=2$};
\draw[->,gray!60!black] (4,-4.0) -- (4,-5.0);
\begin{scope}[yshift=-24mm]
\draw[->,gray] (1.4,-2.6) -- (7.6,-2.6);
\draw[dotted,gray] (1.4,-2.6) -- (7.6,-2.6);
\draw[very thick] (2,-2.6)--(3,-1.7)--(4,-2.6)--(5,-2.6);
\node[above left] at (2.9,-1.75) {\scriptsize $+1$};
\node[above right] at (3.1,-1.75) {\scriptsize $-1$};
\node[below] at (4.5,-2.65) {\scriptsize $0$};
\node[below right] at (5.2,-2.75) {\footnotesize Motzkin path};
\end{scope}
\end{tikzpicture}
\caption{The clone-block correspondence, illustrated on $x=UUUDDUDD$ ($n=4$). Deleting the
forced first $U$ and last $D$ and recording the number of up-steps in each of the $n-1$
interior clone blocks sends $x$ to the occupancy vector $c=(2,0,1)$, that is, to the
Motzkin path with increments $(+1,-1,0)$. A block of occupancy $1$ has the two lifts $UD$
and $DU$ and so carries weight $2$; blocks of occupancy $0$ or $2$ carry weight $1$. The
resulting identification is exact, not merely a comparison.}
\label{fig:motzkin}
\end{figure}

It remains to control the fully invariant sector $\cH_\varnothing$. For integers $0\le h\le L$ define the occupancy spaces
\begin{equation}\label{eq:EhL}
\cE_{h,L}:=\Bigl\{c\in\{0,1,2\}^L:\ h+\textstyle\sum_{i\le k}(c_i-1)\ge0\ \ (1\le k\le L),\ \ h+\sum_{i\le L}(c_i-1)=0\Bigr\},
\end{equation}
with weights and measure
\begin{equation}\label{eq:weights}
w(c):=\prod_{i=1}^L\binom2{c_i},\qquad \mu_{h,L}(c):=\frac{w(c)}{Z_{h,L}} .
\end{equation}
Here $c_i$ records the number of up-steps in the $i$-th clone block ($DD\leftrightarrow0$, $UD,DU\leftrightarrow1$, $UU\leftrightarrow2$). The \emph{native exchange form} is
\begin{equation}\label{eq:native}
\cN_{h,L}(f):=\frac12\sum_{c\in\cE_{h,L}}\mu_{h,L}(c)
\sum_{\substack{i\ne j\\ c-e_i+e_j\in\cE_{h,L}}} c_i(2-c_j)\,\bigl(f(c)-f(c-e_i+e_j)\bigr)^2 .
\end{equation}

Deleting the forced first $U$ and last $D$ of a Dyck word and recording the occupancies of the interior clone blocks identifies $\cH_\varnothing$ with $L^2(\cE_{0,n-1},\mu_{0,n-1})$ unitarily, and
\begin{equation}\label{eq:quotient}
L_n|_{\cH_\varnothing}\ \cong\ \cN_{0,n-1}.
\end{equation}
Two points make \eqref{eq:quotient} exact rather than merely comparable. First, a proposed swap of a $U$ in block $i$ with a $D$ in block $j$ is legal precisely when the target occupancy $c-e_i+e_j$ lies in $\cE_{0,n-1}$: block-boundary word heights equal $1+2\times(\text{occupancy heights})$, and the interior dips of a block never go below the boundary values minus what nonnegativity of the occupancy path already guarantees. Second, the number of such swaps from any \emph{lift} of $c$ is exactly $c_i(2-c_j)$, independent of the lift, while swaps interior to a block connect states in the same occupancy class and contribute nothing to invariant functions.

\subsection{The all-cut lower bound}\label{app:allcut}

We prove the lower bound in Theorem~\ref{thm:gapintro} by conditioning
on the height at each cut. The resulting variances give a lower bound
of $(n+1)/3$. To get $(n+6)/3$, we keep the part of the exchange energy
not used in that comparison and estimate it on the clone-invariant
sector. The matroid input is the deletion inequality
\eqref{eq:deletion}, proved in Section~\ref{sec:matroid}.

Write $\ell=2n$ and $C_n=|\Dn|$, and use the uniform measure $\pi$
for all inner products. Let $\Pi$ be the projection onto constants
and $Q=I-\Pi$. For $0\le k\le\ell$, set
\[
 \mathsf P_k f=\E[f\mid H_k],\qquad
 \mathsf T=\sum_{k=0}^{\ell}(I-\mathsf P_k).
\]
Then $\langle f,\mathsf T f\rangle_\pi
=\sum_{k=0}^{\ell}\E\Var(f\mid H_k)$.

\subsubsection{The sum of the conditional variances}

\begin{lemma}[All-cut variance bound]\label{lem:allcutframe}
For every $n\ge2$ and every function $f$ on $\Dn$,
\begin{equation}\label{eq:allcutframe}
 \sum_{k=0}^{\ell}\E\Var(f\mid H_k)
       \ge\frac{2(\ell+2)}3\Var_\pi(f).
\end{equation}
Equivalently, $\mathsf T\succeq4(n+1)Q/3$.
\end{lemma}

\begin{proof}
For $2\le k\le l\le\ell-2$, let $\rho_{kl}$ be the norm of
conditional expectation from centered functions of $H_l$ to
centered functions of $H_k$. We claim that
\begin{equation}\label{eq:allcutcorr}
 \rho_{kl}=\sqrt{
 \frac{k(k-1)(\ell-l)(\ell-l-1)}
      {l(l-1)(\ell-k)(\ell-k-1)}}.
\end{equation}

The case $k=l$ is immediate, so assume $k<l$.
For $k\le i<l$, write
$T_i g(h)=\E[g(H_{i+1})\mid H_i=h]$ and $r=\ell-i$.
The ballot transition probability gives, for $z(h)=h(h+2)$,
\[
 \Pr(H_{i+1}=h+1\mid H_i=h)
       =\frac{(h+2)(r-h)}{2r(h+1)},
 \qquad T_i z=\frac{r-2}{r}z+3.
\]
The second identity follows by substituting $z(h+1)$ and $z(h-1)$.

We first control how conditional expectation changes the variation
of a function, and then apply this control to eigenfunctions to
obtain the required $L^2$ bound. Measure variation by
\[
 \operatorname{Lip}_z(g)
   =\max_{h<h'}\frac{|g(h')-g(h)|}{z(h')-z(h)},
\]
where the maximum is over heights possible at the relevant cut.
This seminorm is finite and is zero exactly for constant functions.
Two distinct heights at the same cut differ by at least two.
Thus, if $h<h'$ and $X,Y$ are respective next heights, then
$X\le Y$, whatever their choices of steps. Taking $X,Y$
independently with these conditional laws gives
\begin{align*}
 |T_i g(h')-T_i g(h)|
 &\le\operatorname{Lip}_z(g)\,\E[z(Y)-z(X)]\\
 &=\frac{r-2}{r}\operatorname{Lip}_z(g)\,[z(h')-z(h)].
\end{align*}
So $T_i$ contracts this seminorm by $(r-2)/r$.
Its $L^2$ adjoint is backward conditional expectation.
The reverse--complement symmetry gives
$T_i^*z=((i-1)/(i+1))z+3$ and, by the same argument,
the contraction factor $(i-1)/(i+1)$ for $T_i^*$.

Let
\[
 K g=\E[g(H_l)\mid H_k],\qquad
 K^*f=\E[f(H_k)\mid H_l].
\]
The adjoint identity uses the actual marginal laws of the two
heights. The height process is Markov: once its current height
is fixed, the legal future does not depend on the earlier path.
Hence $K=T_kT_{k+1}\cdots T_{l-1}$. Multiplying the one-step
contraction factors shows that $K$ and $K^*$ contract
$\operatorname{Lip}_z$ by $A$ and $B$, respectively, where
\begin{align*}
 A&=\prod_{i=k}^{l-1}\frac{\ell-i-2}{\ell-i}
   =\frac{(\ell-l)(\ell-l-1)}{(\ell-k)(\ell-k-1)},\\
 B&=\prod_{i=k}^{l-1}\frac{i-1}{i+1}
   =\frac{k(k-1)}{l(l-1)}.
\end{align*}

Both maps preserve means. Thus $KK^*$ acts on the centered
functions, where it is self-adjoint and positive semidefinite.
Its largest eigenvalue on this space is $\rho_{kl}^2$.
For any nonzero centered eigenfunction
$KK^*f=\lambda f$, we have $\lambda\ge0$ and
\[
 \lambda\operatorname{Lip}_z(f)
 =\operatorname{Lip}_z(KK^*f)
 \le AB\operatorname{Lip}_z(f).
\]
A nonzero centered function cannot be constant, so its seminorm
is positive and cancels. Thus every such eigenvalue is at most
$AB$, proving $\rho_{kl}^2\le AB$.

To see that this bound is attained, put
$z_j(h)=z(h)-\E z(H_j)$ for $j=k,l$.
Centering the affine conditional-mean identities gives
\[
 Kz_l=Az_k,\qquad K^*z_k=Bz_l,
 \qquad\text{and hence}\qquad KK^*z_k=ABz_k.
\]
The function $z_k$ is nonzero: the alternating path and the
mountain have different heights at every cut
$2\le k\le\ell-2$. Therefore $\rho_{kl}^2=AB$, which proves
\eqref{eq:allcutcorr}.

Let $R=(\rho_{kl})$ on the cuts $2,\ldots,\ell-2$, with symmetric
entries, and set
\[
 v_k=\sqrt{k(k-1)(\ell-k)(\ell-k-1)}.
\]
Summing consecutive products gives
\[
 \frac{(Rv)_k}{v_k}
 =\frac{\sum_{l=2}^{k}l(l-1)}{k(k-1)}
  +\frac{\sum_{l=k+1}^{\ell-2}(\ell-l)(\ell-l-1)}
         {(\ell-k)(\ell-k-1)}
 =\frac{\ell-1}{3}.
\]
Since $R$ is positive entrywise and $v>0$, its largest eigenvalue
is $(\ell-1)/3$.

Now center $f$ and put $g_k=\mathsf P_k f$ and
$S=\sum_k\|g_k\|_2^2$. The heights at cuts $0,1,\ell-1,\ell$ are
deterministic, so $g_k=0$ there. Using \eqref{eq:allcutcorr} for
the other cuts, we get
\[
 \left\|\sum_k g_k\right\|_2^2
 \le\sum_{k,l}\rho_{kl}\|g_k\|_2\|g_l\|_2
 \le\frac{\ell-1}{3}S.
\]
But $S=\langle f,\sum_k g_k\rangle_\pi$. Cauchy--Schwarz gives
$S\le(\ell-1)\|f\|_2^2/3$. Since
$\E\Var(f\mid H_k)=\|f\|_2^2-\|g_k\|_2^2$, summing over the
$\ell+1$ cuts proves \eqref{eq:allcutframe}.
\end{proof}

\subsubsection{The completion-fibre comparison}

For a finite family $F\subseteq\Dn$, let
\[
 V_F(f)=\sum_{x\in F}(f(x)-\overline f_F)^2
       =\frac1{|F|}\sum_{\{x,y\}\subset F}(f(x)-f(y))^2
\]
when $|F|\ge2$, and set $V_F=0$ otherwise. View paths as sets of
up positions. For $|T|=n-1$ and $|S|=n+1$, respectively, put
\[
 U_T=\{T+a\in\Dn\},\qquad V_S=\{S-a\in\Dn\}.
\]
Each of these fibres is a clique of legal exchanges. Write
\[
 \langle f,\mathsf D_-f\rangle_\pi
       =\frac1{C_n}\sum_T V_{U_T}(f),\qquad
 \langle f,\mathsf D_+f\rangle_\pi
       =\frac1{C_n}\sum_S V_{V_S}(f).
\]
On the $b$ bases of a rank-$q$ matroid, the down--up walk deletes
one of the $q$ elements uniformly and then chooses a uniform
completion. Its Dirichlet form is $(qb)^{-1}$ times the sum of
the unnormalized variances on the deletion fibres. The deletion
inequality \eqref{eq:deletion} therefore gives a variance bound of $1/b$
times that sum. Applying this to the Catalan matroid and to its
dual gives
\begin{equation}\label{eq:allcutDU}
                  \mathsf D_-\succeq Q,\qquad \mathsf D_+\succeq Q.
\end{equation}
A segment with no down-steps has no variance, so it needs no
down--up estimate.

At cut $k$, restrict the deletion completions to the suffix and
the addition completions to the prefix:
\[
 U_{T,k}=\{T+a\in\Dn:a>k\},\qquad
 V_{S,k}=\{S-a\in\Dn:a\le k\}.
\]
Define
\begin{align*}
 \langle f,\mathsf A^-f\rangle_\pi
     &=\frac1{C_n}\sum_{k=0}^{\ell}\sum_T V_{U_{T,k}}(f),
 \langle f,\mathsf A^+f\rangle_\pi
     &=\frac1{C_n}\sum_{k=0}^{\ell}\sum_S V_{V_{S,k}}(f).
\end{align*}

\begin{lemma}[The fibre remainder]\label{lem:allcutbudget}
With $\mathsf E^-=2L_n-\mathsf A^-$ and
$\mathsf E^+=2L_n-\mathsf A^+$,
\begin{equation}\label{eq:allcutbudget}
             4L_n\succeq\mathsf T+\mathsf E^-+\mathsf E^+.
\end{equation}
\end{lemma}

\begin{proof}
It is enough to prove $\mathsf A^-+\mathsf A^+\succeq\mathsf T$.
Given $H_k=h$, the prefix and the reverse-complemented suffix are
independent uniform nonnegative paths from height zero to height
$h$. For either segment, of length $a$, its down positions
satisfy the nested constraints
\[
 |I\cap[j]|\le\lfloor j/2\rfloor\quad(1\le j\le a).
\]
These constraints define a matroid. To check augmentation, suppose
$I,J$ satisfy them, $|I|<|J|$, and no element of $J\setminus I$ can
be added to $I$. Each such element lies in a tight prefix for $I$,
so all of them lie in the largest tight prefix. Inside that prefix
$J$ has no more elements than $I$; outside it $J$ is contained in
$I$. This contradicts $|I|<|J|$. The segment paths have exactly
$(a-h)/2$ down positions, so they are the bases of the corresponding
truncation.

The product variance inequality bounds the variance given $H_k=h$
by the sum of the two variances obtained by fixing one segment
and varying the other, averaged over the fixed segments. For the
suffix term, deleting a down position in the reverse complement
deletes an up position in the original suffix. Adjoining the up
positions of the fixed prefix gives $T$, with completions $U_{T,k}$.
For the prefix term, join the prefix down-position core to the
down positions in the fixed suffix and let $S$ be the complement
of that set in $[2n]$. Completing the core at $a\le k$ gives the
up set $S-a\in V_{S,k}$.

If there are $b$ possible paths for the segment being varied,
the segment Poincar\'e bound has a factor $1/b$. Those $b$ full
words have total mass $b/C_n$, leaving the factor $1/C_n$.
Each global core determines the fixed opposite segment, so
each restricted fibre is counted once. Thus
\[
 \E\Var(f\mid H_k)\le\frac1{C_n}
       \left(\sum_T V_{U_{T,k}}(f)+\sum_S V_{V_{S,k}}(f)\right).
\]
Summing over $k$ gives the desired inequality.
\end{proof}

We next compute $\mathsf E^-$ on a single deletion fibre. List its
completion positions as $a_1<\cdots<a_c$. The unit vector
\[
 v_j=\frac{(c-j)e_j-\sum_{i>j}e_i}{\sqrt{(c-j)(c-j+1)}},
 \qquad P_j=v_jv_j^*,\qquad j<c,
\]
compares the $j$th value with the mean of the values to its right.
The $v_j$ form an orthonormal basis of the centered functions on
the fibre. On the suffix beginning at index $q$, the unnormalized
variance is the sum of the squared contrasts $q$ through $c-1$.
In $U_{T,k}$ the $j$th contrast is therefore present for exactly
the $a_j$ cuts with $k<a_j$. The full clique contributes $c$ to
each contrast in $L_n$, since every legal edge has a unique
deletion core. The contributions before dividing by $C_n$ are
\begin{equation}\label{eq:allcutcontrasts}
 \mathsf D_{-,T}=\sum_{j<c}P_j,
 \qquad
 \mathsf E^-_T=\sum_{j<c}(2c-a_j)P_j .
\end{equation}

\subsubsection{The remainder on the clone-invariant sector}

\begin{lemma}[The clone-invariant remainder]\label{lem:allcutclone}
For every $f\in\cH_\varnothing$,
\[
 \langle f,\mathsf E^-f\rangle_\pi
       \ge\frac{10}{3}\langle f,\mathsf D_-f\rangle_\pi,
 \qquad
 \langle f,\mathsf E^+f\rangle_\pi
       \ge\frac{10}{3}\langle f,\mathsf D_+f\rangle_\pi .
\]
\end{lemma}

\begin{proof}
We prove the deletion inequality. The reverse complement
interchanges deletion and addition fibres, reverses the cuts,
and preserves the clone-invariant sector. We use these
inequalities only as comparisons of quadratic forms on that sector.

Fix a deletion core $T$ with $c=|U_T|\ge2$. Read it as a word
with a down-step at each position not in $T$. Its height is
everywhere at least $-2$, since it comes from a Dyck word by
changing one up-step to a down-step. If its first visit to $-1$
is at time $s$, then the valid completions are exactly the
down-steps at or before $s$. Changing any of these to an up-step
raises all subsequent heights by two. Changing a later step
leaves the height at time $s$ negative. There are $(s+1)/2$
down-steps through time $s$, so $s=2c-1$.

The last two of these steps are at positions $2c-2,2c-1$:
the heights at times $2c-3,2c-2,2c-1$ are $1,0,-1$.
These positions form clone block $B_R$ with $R=c-1$. The two
completions in this block have equal values of $f$, so the last
contrast in \eqref{eq:allcutcontrasts} vanishes.

Group the cores by their clone occupancies $\alpha$. A core
missing the forced first up-step has only one completion and
has already been excluded. In the other cores, $R$ is the
first index with $\sum_{i\le R}(\alpha_i-1)=-1$, and
the eligible positions are the vacancies in blocks $1$ through
$R$. Every orientation of the singly occupied blocks occurs
equally often, since the clone swaps permute the cores. The
ordered list of values of $f$ on the completions is the same
for each orientation: only the positions of vacancies within
their blocks can change. Hence we can average the coefficients
in \eqref{eq:allcutcontrasts} with the squared contrasts fixed.

Let $S<R$ be the last earlier block with a vacancy. If there is
none, the two equal completion values in $B_R$ give zero variance.
Any contrast at a position before $B_S$ has $a_j\le2S-1$, so
$2c-a_j\ge5$. It remains to estimate the contrasts at the end
of the list.

\emph{One vacancy at $S$.} The last three values are $(x,y,y)$.
The vacancy at $S$ is equally likely to be at $2S$ or $2S+1$,
so the coefficient of the only possibly nonzero contrast
among the last two averages to
\[
                     2c-2S-\frac12\ge\frac72 .
\]

\emph{Two vacancies at $S$.} The last four values are $(x,x,y,y)$.
With $b=2(R-S)+1\ge3$, the last three coefficients are
$b+1,b,2$. The corresponding squared contrasts are
$(x-y)^2/3$, $2(x-y)^2/3$, and zero. Thus the remainder is
$(b+1/3)(x-y)^2$ on these contrasts, against a variance of
$(x-y)^2$. This gives a coefficient of at least $10/3$.

In either case, after averaging over the orientations the
remainder is at least $10/3$ times the fibre variance. Summing
over the groups and dividing by $C_n$ proves the first inequality.
\end{proof}

\begin{proof}[Proof of Theorem~\ref{thm:gapintro}]
On the mean-zero part of $\cH_\varnothing$, Lemma~\ref{lem:allcutframe}
gives the term $4(n+1)/3$ in \eqref{eq:allcutbudget}.
Lemma~\ref{lem:allcutclone} and \eqref{eq:allcutDU} give $10/3$
from each remainder. Therefore
\[
 4\langle f,L_n f\rangle_\pi
 \ge\left(\frac{4(n+1)}3+\frac{20}3\right)\|f\|_2^2
 =\frac{4(n+6)}3\|f\|_2^2 .
\]
By Lemma~\ref{lem:sectors}, the Rayleigh quotient on each other
clone sector is at least $n$. Since $(n+6)/3\le n$ for $n\ge3$,
the orthogonal sector decomposition gives the lower bound.
Proposition~\ref{prop:gapupper} gives the upper bound $n$.
For $n=2$ the graph is a single unit-rate edge and its gap is $2$.
\end{proof}

\subsection{Pair heat baths and the exact-gap conjecture}\label{app:heatbath}

Let $E_{ij}$ denote heat-bath resampling of the pair $(c_i,c_j)$ from its conditional law given the other coordinates (which fixes $c_i+c_j$), restricted to the legal fiber, and set $Q_{h,L}:=\sum_{i<j}(I-E_{ij})$ as a quadratic form on $L^2(\mu_{h,L})$.

\begin{lemma}[Native versus heat bath]\label{lem:heatbath}
$\cN_{h,L}\ \succeq\ 4\,Q_{h,L}$ for every $h,L$.
\end{lemma}

\begin{proof}
It suffices to compare fiber by fiber. Fix $i<j$ and note first that \emph{the legal states of an $(i,j)$-fiber form an up-set in $c_i$}: moving one unit from the later coordinate $j$ to the earlier coordinate $i$ raises every partial height indexed by $[i,j)$ by one and leaves all others unchanged, so it preserves membership in $\cE_{h,L}$. Consequently a fiber with $c_i+c_j=2$ has legal set $\{(0,2),(1,1),(2,0)\}$, $\{(1,1),(2,0)\}$ or $\{(2,0)\}$; in particular it can never consist of the two extreme states alone. This is exactly the configuration that must be excluded: on a hypothetical fiber $\{(0,2),(2,0)\}$ with no middle state the native form would vanish (the two states differ by two exchanges, not one) while the heat-bath form would be positive, and the asserted comparison would fail. It is the only place in the proof where the up-set property is needed.

The only nontrivial three-state fiber is therefore $(0,2),(1,1),(2,0)$ with relative weights $(1,4,1)$. If the values of $f$ there are $\ell,m,r$, the native form contributes $4(\ell-m)^2+4(m-r)^2$ (rates $2\cdot2$ from the extremes and $1\cdot1$ from the middle, weighted by $1,4$), while four times the heat-bath form is $\tfrac83(\ell-m)^2+\tfrac23(\ell-r)^2+\tfrac83(m-r)^2$. The difference is the perfect square $\tfrac23(\ell-2m+r)^2\ge0$. On every two-state fiber (including the constrained fibers in which one endpoint of a three-state fiber is illegal) the two states are adjacent, the native form is $4(a-b)^2$ or more, and four times the heat-bath form is at most $4(a-b)^2$; equality holds on the unconstrained mixed fibers.
\end{proof}

\end{document}